\documentclass[11pt,a4paper]{article}
\usepackage[margin=25mm,top=23mm,bottom=24mm,footskip=12mm]{geometry}
\usepackage[T1]{fontenc}
\usepackage{amsmath,amssymb,amsthm}
\usepackage{newtxtext,newtxmath}
\usepackage{tikz}
\usepackage{mathrsfs}
\DeclareFontFamily{U}{rsfs}{\skewchar\font127 }
\DeclareFontShape{U}{rsfs}{m}{n}{<-6.5>rsfs5 <6.5-8>rsfs7 <8->rsfs10}{}
\usetikzlibrary{arrows.meta,calc,shapes.geometric}
\usepackage{microtype}
\usepackage[font=small,labelfont=bf,labelsep=period]{caption}
\usepackage[hidelinks,bookmarksnumbered]{hyperref}
\hypersetup{
  pdftitle={Sharp bounds for oscillatory hyper-Hilbert transforms in higher dimensions},
  pdfauthor={Dang Zheng, Jiecheng Chen, Shaolei Ru, Meng Wang, Dashan Fan},
  pdfkeywords={Oscillatory hyper-Hilbert transforms, monomial curves, sharp Lp bounds, endpoint estimates, Lorentz spaces},
  pdflang={en},
  pdfsubject={Strong, weak and Lorentz bounds for oscillatory hyper-Hilbert transforms along monomial curves}
}

\numberwithin{equation}{section}
\allowdisplaybreaks[1]

\newtheoremstyle{knownstyle}
  {\topsep}{\topsep}{\itshape}{}{\bfseries}{}{0.5em}{#1\thmnote{ \textup{#3}}}
\theoremstyle{knownstyle}
\newtheorem*{known}{Theorem A}

\theoremstyle{plain}
\newtheorem{thm}{Theorem}[section]
\newtheorem{lem}[thm]{Lemma}
\newtheorem{prop}[thm]{Proposition}

\theoremstyle{remark}
\newtheorem*{rmk}{Remark}

\newcommand{\R}{\mathbb{R}}
\newcommand{\Z}{\mathbb{Z}}

\newcommand{\la}{\lambda}
\newcommand{\ta}{\tau}
\newcommand{\supp}{\operatorname{supp}}
\newcommand{\sgn}{\operatorname{sgn}}
\newcommand{\eps}{\varepsilon}
\newcommand{\cE}{\mathcal{E}}
\newcommand{\cI}{\mathcal{I}}
\newcommand{\cD}{\mathcal{D}}
\newcommand{\cB}{\mathcal{B}}
\newcommand{\diag}{\operatorname{diag}}
\newcommand{\ang}{\mathcal{C}}

\definecolor{AxisInk}{HTML}{233349}
\definecolor{Edge}{HTML}{006567}
\definecolor{Inside}{HTML}{D6EFEB}
\definecolor{Outside}{HTML}{FBEFE7}
\definecolor{WeakInk}{HTML}{995000}
\definecolor{WeakMark}{HTML}{FFB01D}
\definecolor{FailInk}{HTML}{9E3926}
\definecolor{Guide}{HTML}{8997A5}

\newcommand{\PhaseDiagram}{%
\begin{tikzpicture}[x=13.24cm,y=7.85cm,>=Stealth,
    font=\normalsize, text=AxisInk, line cap=round,line join=round,
    guide/.style={draw=Guide,line width=.38pt,dash pattern=on 3pt off 2.45pt},
    edgeLabel/.style={text=Edge,inner sep=2pt},
    endpoint/.style={anchor=west,inner sep=2.2pt}]
  \pgfmathsetmacro{\dimn}{3}
  \pgfmathsetmacro{\aaN}{1/(2*\dimn)}
  \pgfmathsetmacro{\bbN}{1/(\dimn+1)}
  \coordinate (U) at (\aaN,1-\aaN);
  \coordinate (A) at (\aaN,\aaN);
  \coordinate (V) at (\bbN,.5);
  \fill[Outside] (0,0) rectangle (1,1);
  \fill[Inside] (0,0)--(A)--(V)--(U)--(0,1)--cycle;
  \draw[guide] (0,1)--(1,1)--(1,0);
  \draw[guide] (0,1-\aaN)--(U)--(\aaN,0);
  \draw[guide] (0,\aaN)--(A);
  \draw[guide] (0,.5)--(V)--(\bbN,0);
  \draw[AxisInk,-{Stealth[length=5.3pt]},line width=.72pt] (0,0)--(1.036,0)
    node[right=1pt] {$\alpha/\beta$};
  \draw[AxisInk,-{Stealth[length=5.3pt]},line width=.72pt] (0,0)--(0,1.065)
    node[above=1pt] {$1/p$};
  \node[below left=2pt] at (0,0) {$0$};
  \foreach \xx/\lab in {\aaN/{\tfrac1{2n}},\bbN/{\tfrac1{n+1}},.5/{1/2},.75/{3/4},1/{1}}{
    \draw[AxisInk,thin] (\xx,0)--++(0,-.011);
    \node[below=2pt] at (\xx,-.011) {$\lab$};}
  \foreach \yy/\lab in {\aaN/{\tfrac1{2n}},.5/{1/2},{1-\aaN}/{1-\tfrac1{2n}},1/{1}}{
    \draw[AxisInk,thin] (0,\yy)--++(-.006,0);
    \node[left=2pt] at (-.006,\yy) {$\lab$};}
  \draw[Edge,line width=1.26pt] (0,0)--(A)--(V)--(U)--(0,1);
  \node[edgeLabel] at (.079,.767) {$1-r$};
  \node[edgeLabel] at (.08,.233) {$r$};
  \node[edgeLabel,fill=Inside,align=center,inner sep=2pt] at (.093,.50)
    {\bfseries Strong\\[-1pt]\bfseries type};
  \node[text=FailInk,font=\bfseries\large] at (.777,.50) {No weak type};
  \draw[Edge,thin] ($(U)!.44!(V)$)--(.321,.666)--(.365,.666)
    node[endpoint,text=Edge] {$3/2-(n+1)r$};
  \draw[Edge,thin] ($(A)!.44!(V)$)--(.321,.334)--(.365,.334)
    node[endpoint,text=Edge] {$(n+1)r-1/2$};
  \draw[Edge,thin] (V)--(.365,.50)
    node[endpoint,text=Edge] {$\bigl(\tfrac1{n+1},\tfrac12\bigr)$};
  \draw[WeakInk,line width=.65pt] (U)--(.276,.897)--(.365,.897)
    node[endpoint,text=WeakInk] {$\bigl(\tfrac1{2n},1-\tfrac1{2n}\bigr)$\quad\textbf{Weak type only}};
  \draw[FailInk,line width=.65pt] (A)--(.276,.103)--(.365,.103)
    node[endpoint,text=FailInk] {$\bigl(\tfrac1{2n},\tfrac1{2n}\bigr)$\quad\textbf{No weak type}};
  \fill[Edge] (V) circle[radius=2.9pt];
  \draw[FailInk,fill=white,line width=1.35pt] (A) circle[radius=3.4pt];
  \node[diamond,draw=WeakInk,fill=WeakMark,line width=1.05pt,inner sep=0pt,minimum size=9.3pt] at (U) {};
  \foreach \yy in {0,1}\draw[AxisInk,fill=white,line width=.82pt] (0,\yy) circle[radius=2.1pt];
\end{tikzpicture}}

\begin{document}

\renewenvironment{abstract}
  {\small{\centering\bfseries\abstractname\par}\smallskip\noindent}
  {\par}

{\centering\LARGE\bfseries Sharp bounds for oscillatory\\[3pt]
hyper-Hilbert transforms in higher dimensions\par}
\vspace{8pt}
\begingroup
\renewcommand{\thefootnote}{\fnsymbol{footnote}}
\centering\large
Dang Zheng\footnote[2]{%
  School of Mathematical Sciences, Zhejiang Normal University, Jinhua 321004, China.\newline
  Email\enspace \href{mailto:202520500542@zjnu.edu.cn}{\texttt{202520500542@zjnu.edu.cn}}.}\hspace{1.6em}%
Jiecheng Chen\footnote[3]{%
  School of Mathematical Sciences, Zhejiang Normal University, Jinhua 321004, China.\newline
  Email\enspace \href{mailto:jcchen@zjnu.edu.cn}{\texttt{jcchen@zjnu.edu.cn}}.}\hspace{1.6em}%
Shaolei Ru\footnote[4]{%
  School of Mathematical Sciences, Zhejiang Normal University, Jinhua 321004, China.\newline
  Email\enspace \href{mailto:rushaolei@zjnu.edu.cn}{\texttt{rushaolei@zjnu.edu.cn}}.}\hspace{1.6em}%
Meng Wang\footnote[5]{%
  School of Mathematical Sciences, Zhejiang University, Hangzhou 310058, China.\newline
  Email\enspace \href{mailto:mathdreamcn@zju.edu.cn}{\texttt{mathdreamcn@zju.edu.cn}}.}\hspace{1.6em}%
Dashan Fan\footnote[1]{%
  School of Mathematical Sciences, Zhejiang Normal University, Jinhua 321004, China. Department of Mathematical Sciences, University of Wisconsin--Milwaukee, Milwaukee, WI 53211, USA.\newline
  Email\enspace \href{mailto:fan@uwm.edu}{\texttt{fan@uwm.edu}}.\quad\textit{Corresponding author.}}\par
\endgroup
\setcounter{footnote}{0}
\vspace{8pt}

\begin{abstract}
For $n\geqslant 3$ and $x\in\R^n$, we study the oscillatory hyper-Hilbert transform
\[
 \mathscr{T}_{\alpha,\beta}f(x)=\int_0^1 f(x-\Gamma(t))e^{it^{-\beta}}\,\frac{dt}{t^{1+\alpha}}
\]
along $\Gamma(t)=(t^{p_1},\ldots,t^{p_n})$, where $0<p_1<\cdots<p_n$ and $\beta>\alpha>0$. We determine the sharp strong and weak $(p,p)$ ranges for $1<p<\infty$. In particular, when $\beta=2n\alpha$,
\[
 \mathscr{T}_{\alpha,\beta}:L^p\to L^{p,\infty}
 \quad\Longleftrightarrow\quad \frac{2n}{2n-1}\leqslant p<2n.
\]
Strong type fails at the left endpoint. At the right endpoint we obtain $\mathscr{T}_{\alpha,\beta}:L^{2n,1}\to L^{2n}$. We use Sobolev estimates for curve averages, $\ell^2$ decoupling and almost orthogonality of products.
\end{abstract}

\smallskip
{\footnotesize
\par}

\section{Introduction}

Let $\Gamma$ be a curve through the origin in $\R^n$. The classical Hilbert transform along $\Gamma$ is given by
\[
 \operatorname{p.v.}\int_{-1}^{1}f(x-\Gamma(t))\,\frac{dt}{t},\qquad x\in\R^n
\]
(see \cite{NRW,SW}). For kernels of order $1+\alpha$, $\alpha>0$, oscillation provides cancellation \cite{Feff,W}. For the two-sided kernel $e^{i|t|^{-\beta}}|t|^{-\alpha}/t$, see Chandarana \cite{Ch} and Laghi and Lyall \cite{LL}.

In this paper we consider the one-sided case. Let $n\geqslant3$, $0<p_1<\cdots<p_n$ and
\[
 \Gamma(t)=(t^{p_1},t^{p_2},\ldots,t^{p_n}),\qquad t>0.
\]
For $f\in\mathscr{S}(\R^n)$, we define the oscillatory hyper-Hilbert transform along $\Gamma$ by
\begin{equation}\label{intro-op}
 \mathscr{T}_{\alpha,\beta}f(x)=\int_0^1 f(x-\Gamma(t))e^{it^{-\beta}}\,\frac{dt}{t^{1+\alpha}},
\end{equation}
where $\beta>\alpha>0$. The integral is understood as $\lim_{\eps\to0^+}\int_\eps^1$ and converges by integration by parts.

Improving an earlier result of Chandarana \cite{Ch}, Chen, Fan, Wang and Zhu proved the following theorem.

\begin{known}[{\cite[Theorem~1 and Remark~4]{CFW}}]
Suppose that $0<p_1<\cdots<p_n$. Then
\[
 \|\mathscr{T}_{\alpha,\beta}f\|_{L^p(\R^n)}\leqslant C\|f\|_{L^p(\R^n)}
\]
whenever $\beta>(n+1)\alpha$ and
\[
 \frac{2\beta}{2\beta-(n+1)\alpha}<p<\frac{2\beta}{(n+1)\alpha}.
\]
Moreover, this estimate remains valid for $p=2$ when $\beta=(n+1)\alpha$.
\end{known}

Subsequently, Chen, Fan and Zhu \cite{CFZ} proved that
\[
 \mathscr{T}_{\alpha,\beta}:L^2(\R^n)\to L^2(\R^n)
 \quad\Longleftrightarrow\quad\beta\geqslant(n+1)\alpha.
\]
For general plane curves we refer to Chen, Damtew and Zhu \cite{CDZ} and Li and Yu \cite{LY}, and for more general phases and amplitudes to Folch-Gabayet and S\'aenz \cite{FG}. Chen, Fan and Wang \cite{Var} considered variable curves in $\R^2$ and $\R^3$.

The sharp range of $p$ and the endpoint estimates were obtained in the plane by Chen, Fan, Ru and Wang \cite[Theorem~1.1]{Planar}. For $n\geqslant3$ the derivative of the phase may have a zero of order $n$. We determine how this degeneracy affects the range of $p$.

The following theorem is the main result of this paper.

\begin{thm}\label{result}
Let $n\geqslant 3$, $0<p_1<\cdots<p_n$, $\beta>\alpha>0$ and $1<p<\infty$. For the operator $\mathscr{T}_{\alpha,\beta}$ defined in \eqref{intro-op}, we have
\begin{enumerate}
\item[\textup{(i)}] if $\mathscr{T}_{\alpha,\beta}$ is of weak type $(p,p)$, then
\begin{equation}\label{strips}
 \frac{\alpha}{\beta}\leqslant \frac1p\leqslant 1-\frac{\alpha}{\beta},\qquad
 \frac{(n+1)\alpha}{\beta}-\frac12\leqslant \frac1p\leqslant \frac32-\frac{(n+1)\alpha}{\beta};
\end{equation}
\item[\textup{(ii)}] if \eqref{strips} holds, then
\[
 \|\mathscr{T}_{\alpha,\beta}f\|_{L^p(\R^n)}\leqslant C\|f\|_{L^p(\R^n)}
\]
except at the two points $\beta=2n\alpha$, $p\in\{2n/(2n-1),\,2n\}$;
\item[\textup{(iii)}] when $\beta=2n\alpha$, $\mathscr{T}_{\alpha,\beta}$ is of weak type $(p,p)$ but unbounded on $L^p(\R^n)$ at $p=2n/(2n-1)$, whereas at $p=2n$ it satisfies
\[
 \|\mathscr{T}_{\alpha,\beta}f\|_{L^{2n}(\R^n)}\leqslant C\|f\|_{L^{2n,1}(\R^n)}
\]
and fails to be of weak type $(2n,2n)$.
\end{enumerate}
\end{thm}

\begin{figure}[!ht]
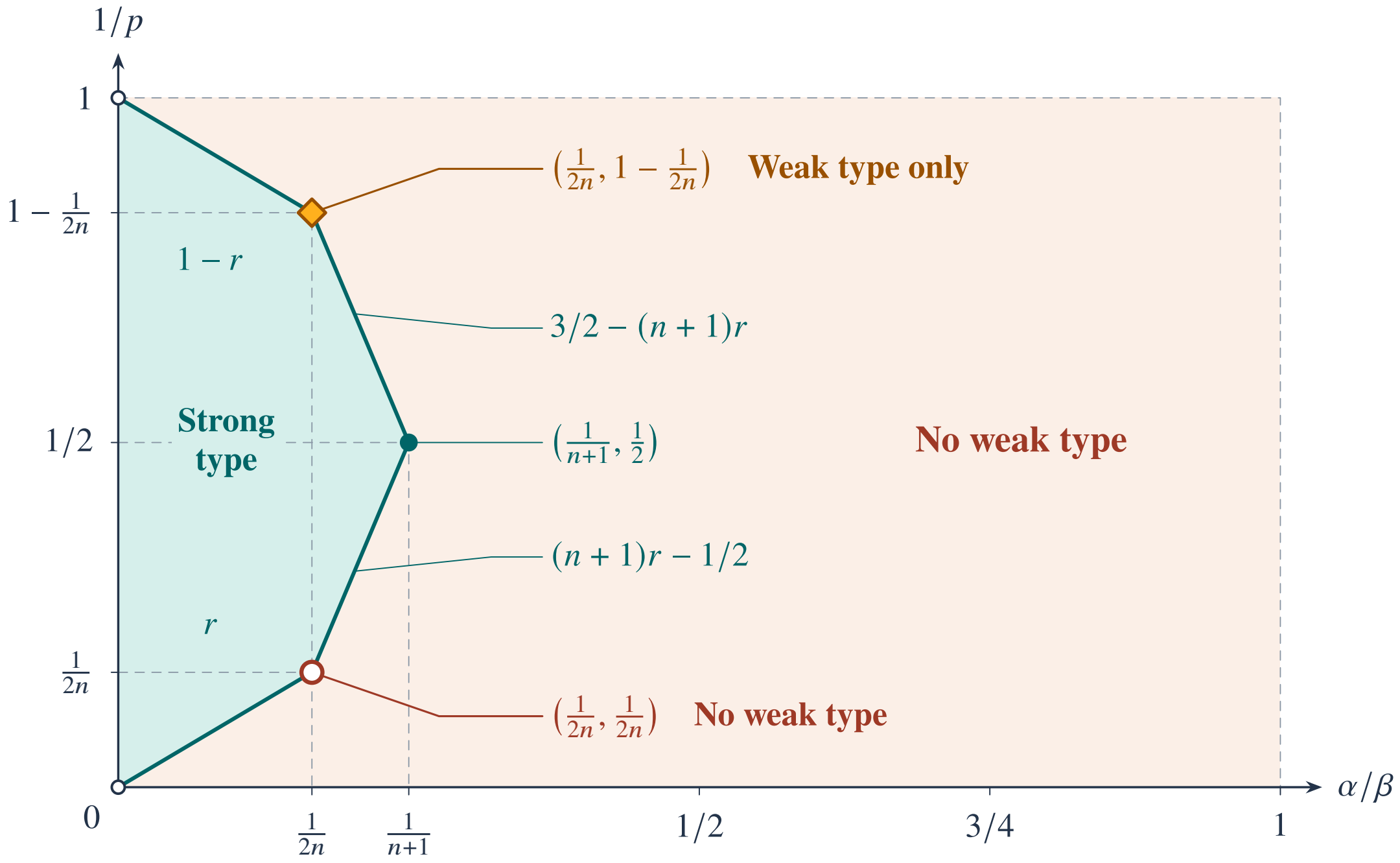

\centering
\resizebox{.90\linewidth}{!}{\PhaseDiagram}
\caption{The region $\mathcal R_n$ for $n\geqslant3$, drawn for $n=3$. Strong type holds in green, including the solid edges and the tip. The diamond gives weak type only. Weak type fails at the red circle and outside $\mathcal R_n$.}\label{fig:range}
\end{figure}

Put $r=\alpha/\beta$, $s=\beta/\alpha$. Let $\mathcal R_n$ denote the region in $(0,1)^2$ given by \eqref{strips} in the $(r,1/p)$ plane (Fig.~\ref{fig:range}). Theorem~\ref{result} gives the following ranges of $p$.
\[
\renewcommand{\arraystretch}{1.42}
\begin{array}{c|cc}
 s & \text{Strong type} & \text{Weak type}\\ \hline
 1<s<n+1 & \varnothing & \varnothing\\
 s=n+1 & \{2\}&\{2\}\\
 n+1<s<2n &
 \big[\tfrac{2s}{3s-2n-2},\tfrac{2s}{2n+2-s}\big] &
 \big[\tfrac{2s}{3s-2n-2},\tfrac{2s}{2n+2-s}\big]\\
 s=2n & \big(\tfrac{2n}{2n-1},2n\big)&\big[\tfrac{2n}{2n-1},2n\big)\\
 s>2n &\big[\tfrac{s}{s-1},s\big]&\big[\tfrac{s}{s-1},s\big]
\end{array}
\]
For instance, when $p=4$, the range $0<r<1/(2n+2)$ in Theorem~A extends to $0<r\leqslant3/(4n+4)$.

\begin{rmk}
Write $T_n=\mathscr T_{\alpha,\beta}$ on $\R^n$. Formally putting $n=2$ in \eqref{strips} gives the conditions in \cite[Theorem~1.1]{Planar},
\[
 r\leqslant \frac1p\leqslant 1-r,\qquad
 3r-\frac12\leqslant \frac1p\leqslant \frac32-3r.
\]
The five cases have the same form for all $n\geqslant2$. The critical values of $s=\beta/\alpha$ are
\[
 3,\ 4\quad (n=2),\qquad n+1,\ 2n\quad (n\geqslant3).
\]
At $s=q=2n$ the endpoint estimates in both cases read
\[
 T_n:L^{q'}\to L^{q',\infty},\qquad
 T_n:L^{q,1}\to L^q,\qquad
 T_n:L^q\not\to L^{q,\infty},\qquad q'=\frac q{q-1}.
\]
For $n=2$ the middle estimate follows by summing \cite[(4.1)]{Planar} over the levels of $f$. Fixing $\beta=4\alpha$ in all dimensions gives
\[
 \begin{array}{c|cc}
 & \text{Strong type} & \text{Weak type}\\ \hline
 T_2 &(4/3,4)&[4/3,4)\\
 T_3 &\{2\}&\{2\}\\
 T_n\ (n\geqslant4)&\varnothing&\varnothing
 \end{array}
\]

Let $R\geqslant1$, $B_R=[-R,R]^{n-2}$ and choose $\psi\in C_c^\infty(\R^{n-2})$ equal to one on $B_2$. For $f\in\mathscr S(\R^2)$ put $F_R(x,z)=f(x)\psi(z/R)$. Since $0<t^{p_i}\leqslant1$ for $0<t\leqslant1$,
\[
 T_n F_R(x,z)=T_2 f(x)\quad(z\in B_R),\qquad
 \|F_R\|_p=R^{(n-2)/p}\|\psi\|_p\|f\|_p.
\]
Thus for $Y=L^p$ or $L^{p,\infty}$ the product measure gives
\[
 \|T_2 f\|_{Y(\R^2)}=(2R)^{-(n-2)/p}\|T_n F_R\|_{Y(\R^2\times B_R)}
 \leqslant 2^{-(n-2)/p}\|\psi\|_p\|T_n\|_{L^p\to Y}\|f\|_p.
\]
Projection preserves $(r,p)$ and misses part of the planar range. Indeed,
\[
 \frac1{n+1}<r\leqslant\frac13
 \quad\Longrightarrow\quad T_2:L^2\to L^2,\qquad T_n:L^2\not\to L^{2,\infty}.
\]
\end{rmk}

Below we briefly sketch the proof of Theorem~\ref{result}. First, we adopt a dyadic decomposition as in \cite{Var,CFW}. Letting $t=\ta s$ with $0<\ta\leqslant 1$, we have
\[
 \int_{\ta/2}^{\ta} f(x-\Gamma(t))e^{it^{-\beta}}\,\frac{dt}{t^{1+\alpha}}
 =\ta^{-\alpha}\int_{1/2}^1 f(x-\Gamma(\ta s))e^{i\ta^{-\beta}s^{-\beta}}\,\frac{ds}{s^{1+\alpha}}.
\]
The kernel has mass comparable to $\ta^{-\alpha}$ in absolute value. Integration by parts gives
\[
 \Big|\int_{\ta/2}^{\ta}e^{it^{-\beta}}\frac{dt}{t^{1+\alpha}}\Big|
 \leqslant C\ta^{\beta-\alpha}.
\]
For the necessary conditions we adapt the coherent packet construction of \cite[Sections~1.1--1.2]{Planar}. We vary the packet width at a single scale to obtain \eqref{strips} and use a common output rectangle on many scales to test the endpoint. By a change of variables we may take $p_1=1$. Put
\[
 \la=\ta^{-\beta},\qquad \la^{-1/(n+1)}\leqslant d\leqslant d_0,\qquad
 h=\frac{\ta}{\la d^n}.
\]
At about $d^{-1}$ points $v\in[5/4,7/4]$ separated by $d$, choose $b_i(v)$ so that
\[
 P_v(u)=u^{-\beta}-\sum_{i=2}^n b_i(v)u^{p_i},\qquad
 P_v^{(k)}(v)=0\quad(2\leqslant k\leqslant n).
\]
For $|u-v|<d/4$, $X=x_1/\ta$ and $|x_1|\leqslant ch$, Taylor's formula gives
\[
 \la|P_v(u+X)-P_v(u)-XP_v'(v)|\leqslant C\la |X|d^n\leqslant Cc.
\]
Thus the packets have a common output rectangle $Q$. Let $1/p+1/p'=1$. Under weak type $(p,p)$, random signs and the adjoint identity give
\[
 \ta^{\beta/a-\alpha}d^{1/2-n/a}\leqslant C\quad(a=p,p'),\qquad
 \begin{aligned}
 d=d_0&\ \Longrightarrow\ r\leqslant 1/a,\\
 d=\la^{-1/(n+1)}&\ \Longrightarrow\ (n+1)r\leqslant 1/2+1/a.
 \end{aligned}
\]
At $\beta=2n\alpha$, $q=2n$, both powers vanish for $a=q$. On $N$ scales $\ta_j=4^{-j}$ with the same $Q$, Section~\ref{sec:multiscale-test} gives
\[
 \|f_N\|_{q,u}\leqslant C_u|Q|^{1/q}N^{1/u},\qquad
 \|\mathscr T_{\alpha,\beta}f_N\|_{q,\infty}\geqslant C^{-1}|Q|^{1/q}N^{1/2}.
\]
Taking $u=q$ rules out weak type $(q,q)$ and, by duality, strong type $(q',q')$.

For sufficiency, write
\[
 \mathscr T_{\alpha,\beta}=T_0+\sum_{j\geqslant0}\la_j^r A_j,\qquad
 \la_j=2^{j\beta},\qquad E_j=\diag(2^{-jp_i})_{i=1}^n.
\]
Here $T_0$ is convolution with a finite measure. The phase for $A_j$ is
\[
 \la_j\Phi(s,\eta)=\la_j(s^{-\beta}+\eta\cdot\Gamma(s)),\qquad
 \eta=-2\pi E_j\xi/\la_j.
\]
In the plane $\partial_s\Phi$ has zeros of multiplicity at most two by \eqref{eq:vandermonde}. In dimension $n$ we have
\[
 \partial_s^h\Phi(v,\eta)=0\ (1\leqslant h\leqslant n)
 \quad\Longleftrightarrow\quad\eta=\Sigma(v),\qquad
 \partial_s^{n+1}\Phi(v,\Sigma(v))\ne0.
\]
For a cap $S_{jdv}$ near this curve put $d=2^\ell\la_j^{-1/(n+1)}$ $(\ell\geqslant0)$ and $\Lambda=\la_j d^{n+1}$. For $2\leqslant p<\infty$, van der Corput and interpolation give
\[
 \|S_{jdv}\|_{L^p\to L^p}\leqslant Cd\Lambda^{-2/(np)}
 =Cd\Lambda^{-1/p}\Lambda^{(n-2)/(np)}.
\]
For $n\geqslant3$ we remove the last factor near $p=2n$ by lifting the curve to $\R^{n+1}$ and fixing the last frequency. The Sobolev estimates for curve averages \cite{BGHS,KLO,PS}, in the form of \cite[Theorem~4.1]{KLO}, give
\begin{align*}
 L=n+1:\quad &\|A_j\|_{L^p\to L^p}\leqslant C_p\la_j^{-1/p}
 &&(p>2n),\\
 L=n:\quad &\|S_{jdv}\|_{L^p\to L^p}\leqslant C_p d\Lambda^{-1/p}
 &&(p>2(n-1)).
\end{align*}
The first estimate and the sharp function method \cite{FS} give the boundary $r=1/p$, $p>2n$ (Section~\ref{sec:interior}). In the plane the fourth moment involves pairs of arcs and Rubio de Francia's inequality \cite{Rubio,Planar}. In Section~\ref{products} the $2n$th moment involves $n$ separated arcs. We use the Vandermonde determinant and $\ell^2$ decoupling \cite{BDG,GLYZ,KLO} on both sides of $2n$, since
\[
 2(n-1)<2n<n(n+1).
\]
Section~\ref{cross} uses the Fourier support of $g_{jDv}\overline{g_{jdw}}$ to sum over $j$ on $(n+1)r=1/2+1/p$, $2\leqslant p<2n$. At $\beta=2n\alpha$ we group the pairs $(j,d)$ in Sections~\ref{height} and \ref{trans} by
\[
 2^b\leqslant\la_j d^n<2^{b+1}.
\]
Summing the distribution estimates at $p_-<2n<p_+$ gives
\[
 |f|\leqslant\chi_E\quad\Longrightarrow\quad
 \|\mathscr T_{\alpha,\beta}f\|_{2n}\leqslant C|E|^{1/(2n)}.
\]
Summation over the levels of $f$ and duality yield the two endpoint bounds.

Throughout the paper $C$ denotes a positive constant which may vary from line to line. We write $|E|$ and $\chi_E$ for the Lebesgue measure and the characteristic function of $E$, and abbreviate $\|f\|_{L^p(\R^n)}$ and $\|S\|_{L^p(\R^n)\to L^a(\R^n)}$ to $\|f\|_p$ and $\|S\|_{L^p\to L^a}$.

\section{Proof of the necessary conditions}

Put
\[
 T=\mathscr{T}_{\alpha,\beta},\qquad q=2n,\qquad P=\max\{p,p'\},\qquad 1/p+1/p'=1.
\]
Then $(r,1/p)\in\mathcal{R}_n$ if and only if
\[
 r\leqslant \frac1P,\qquad (n+1)r\leqslant \frac12+\frac1P.
\]
Making the change of variables $t=s^{1/p_1}$ in \eqref{intro-op}, we have
\[
 e^{it^{-\beta}}\,\frac{dt}{t^{1+\alpha}}
 =\frac1{p_1}e^{is^{-\beta/p_1}}\,\frac{ds}{s^{1+\alpha/p_1}},
 \qquad t^{p_i}=s^{p_i/p_1},\qquad \frac{\alpha/p_1}{\beta/p_1}=r.
\]
Thus, without loss of generality, we may assume that
\[
 1=p_1<p_2<\cdots<p_n,\qquad \Gamma(t)=(t^{p_1},\ldots,t^{p_n}).
\]
Constants may depend on $n$, the exponents and fixed cutoffs, and are uniform in all truncations and finite sums. For $1<a<\infty$ and $1\leqslant u\leqslant\infty$, put
\[
 \langle f,g\rangle=\int_{\R^n} f\bar{g}\,dx,\quad
 \mu_f(t)=|\{x\in\R^n:|f(x)|>t\}|,\quad
 \|f\|_{a,u}=\big\|t\,\mu_f(t)^{1/a}\big\|_{L^u((0,\infty),\,dt/t)}.
\]
We also set $\sgn z=z/|z|$ for $z\in\mathbb{C}\setminus\{0\}$ and $\sgn 0=0$.

Let $f\in\mathscr{S}(\R^n)$. For $0<\delta<\eps\leqslant 1$, integrating by parts gives
\[
\begin{aligned}
 \int_\delta^\eps e^{it^{-\beta}}f(x-\Gamma(t))\,\frac{dt}{t^{1+\alpha}}
 &=\frac{i}{\beta}\Big[t^{\beta-\alpha}e^{it^{-\beta}}f(x-\Gamma(t))\Big]_\delta^\eps
   -\frac{i}{\beta}\int_\delta^\eps e^{it^{-\beta}}\partial_t\big(t^{\beta-\alpha}f(x-\Gamma(t))\big)\,dt.
\end{aligned}
\]
Since $p_1=1$, we have $|\Gamma'(t)|\leqslant C$ for $0<t\leqslant 1$, and hence
\[
 \big|\partial_t\big(t^{\beta-\alpha}f(x-\Gamma(t))\big)\big|
 \leqslant C t^{\beta-\alpha-1}|f(x-\Gamma(t))|
          +Ct^{\beta-\alpha}|\nabla f(x-\Gamma(t))|.
\]
As $\beta>\alpha$, the integral converges pointwise and in $L^a$ as $\delta\to0^+$. Minkowski's inequality gives
\begin{equation}\label{tail}
 \Big\|\int_0^\eps e^{it^{-\beta}}f(\cdot-\Gamma(t))\,\frac{dt}{t^{1+\alpha}}\Big\|_a
 \leqslant C\eps^{\beta-\alpha}\|f\|_a+C\eps^{\beta-\alpha+1}\|\nabla f\|_a
 \qquad(1\leqslant a\leqslant \infty).
\end{equation}
For a smooth factor $\chi(t/\eps)$ supported in $0\leqslant t\leqslant C\eps\leqslant1$, \eqref{tail} still holds. The term from differentiating the cutoff has $L^a$ norm at most
\[
 \frac{\|\chi'\|_\infty}{\beta\eps}\|f\|_a\int_0^{C\eps} t^{\beta-\alpha}\,dt
 \leqslant C\eps^{\beta-\alpha}\|f\|_a.
\]
Let $T_\eps$ denote the truncated operator obtained by integrating over $[\eps,1]$ in \eqref{intro-op}, and put $Jf(x)=\overline{f(-x)}$. A change of variables shows that
\[
 T_\eps^*g(x)=\int_\eps^1 e^{-it^{-\beta}}g(x+\Gamma(t))\,\frac{dt}{t^{1+\alpha}}
 =JT_\eps Jg(x),\qquad \langle Ju,Jv\rangle=\langle v,u\rangle.
\]
For $f,g\in\mathscr{S}(\R^n)$, letting $\eps\to 0^+$ and using \eqref{tail}, we obtain
\[
 \langle Tf,g\rangle=\langle f,JTJg\rangle=\langle T(Jg),Jf\rangle.
\]
Thus
\[
 T^*=JTJ,\qquad \|T\|_{L^p\to L^p}=\|T\|_{L^{p'}\to L^{p'}}.
\]
Suppose $T$ is of weak type $(p,p)$. For $|F|<\infty$,
\[
 \int_F |Tf|\,dx\leqslant \int_0^\infty\min\big\{|F|,t^{-p}\|Tf\|_{p,\infty}^p\big\}\,dt
 \leqslant p'|F|^{1/p'}\|Tf\|_{p,\infty}.
\]
For $f,g\in C_c^\infty(\R^n)$ with $|f|\leqslant\chi_E$, $|g|\leqslant\chi_F$ and $|E|,|F|<\infty$, apply this bound to $Tf$ on $F$ and to $T(Jg)$ on $-E$. We obtain
\begin{equation}\label{testing}
 |\langle Tf,g\rangle|\leqslant C|E|^{1/a}|F|^{1/a'}
 \qquad\big(a\in\{p,p'\},\ |f|\leqslant \chi_E,\ |g|\leqslant \chi_F\big).
\end{equation}
For measurable $|g|\leqslant\chi_F$ and $\rho>0$, take
\[
 K\subset F\subset O,\qquad |O\setminus K|<\rho,\qquad 0<\delta<\operatorname{dist}(K,O^c),
\]
where $K$ is compact and $O$ is open. For a nonnegative mollifier $\varphi_\delta$ of mass one supported in $B(0,\delta)$,
\[
 |\varphi_\delta*(g\chi_K)|\leqslant \chi_O,\qquad
 \lim_{\delta\to 0^+}\|\varphi_\delta*(g\chi_K)-g\|_1
 =\|g\chi_K-g\|_1<\rho.
\]
Apply \eqref{testing} with $O$ and $\varphi_\delta*(g\chi_K)$ in place of $F$ and $g$. Since $Tf\in L^\infty$ and $|O|\leqslant |F|+\rho$, letting first $\delta\to0^+$ and then $\rho\to0^+$ proves \eqref{testing} for $g$.

\subsection{Necessary conditions for weak type \texorpdfstring{$(p,p)$}{(p,p)}}

Let $0<\ta\ll1$, $\la=\ta^{-\beta}$ and $\la^{-1/(n+1)}\leqslant d\leqslant d_0\ll1$. Put
\[
 h=\frac{\ta}{\la d^n}\leqslant \ta d,\qquad
 w_i\geqslant C\ta^{p_i-1}h\quad(2\leqslant i\leqslant n),\qquad
 W=\prod_{i=2}^n w_i.
\]
Choose
\[
 \mathcal V\subset[5/4,7/4],\qquad |v-v'|\geqslant d\quad(v\ne v'),\qquad C^{-1}d^{-1}\leqslant\#\mathcal V\leqslant Cd^{-1}.
\]
For $v\in\mathcal V$, choose $b_2(v),\ldots,b_n(v)$ so that
\[
 P_v(s)=s^{-\beta}-\sum_{i=2}^n b_i(v)s^{p_i},\qquad
 P_v^{(k)}(v)=0\quad(2\leqslant k\leqslant n).
\]
Writing $(x)_k=\prod_{l=0}^{k-1}(x-l)$, the equations $P_v^{(k)}(v)=0$ become the linear system
\[
 \sum_{i=2}^n(p_i)_k v^{p_i-k}b_i(v)=(-\beta)_k v^{-\beta-k}\qquad(2\leqslant k\leqslant n).
\]
Since $(x)_k=x(x-1)(x-2)_{k-2}$ and $(x-2)_{k-2}$ is monic of degree $k-2$, the Vandermonde determinant formula gives
\[
 \det\big((p_i)_k v^{p_i-k}\big)_{k,i=2}^n
 =v^{\sum_{i=2}^n p_i-(n-1)(n+2)/2}
  \prod_{i=2}^n p_i(p_i-1)\prod_{2\leqslant i<l\leqslant n}(p_l-p_i)\ne 0.
\]
In particular, the coefficients $b_i(v)$ are smooth and uniformly bounded on $[5/4,7/4]$.

Choose $\eta,\psi\in C_c^\infty(\R)$ with
\[
 0\leqslant\eta,\psi\leqslant1,\quad \eta\not\equiv0,\quad\supp\eta\subset(-1/4,1/4),\quad\psi(s)=1\ \ (|s|\leqslant1).
\]
For $y_1<0$ put
\[
 u=-y_1/\ta,\qquad z_i=y_i+(-y_1)^{p_i}\quad(2\leqslant i\leqslant n),\qquad
 dy=\ta\,du\,dz.
\]
We set $f_v(y)=0$ for $y_1\geqslant 0$, and for $y_1<0$ we define
\[
 f_v(y)=\eta\Big(\frac{u-v}{d}\Big)\Big(\prod_{i=2}^n\psi\Big(\frac{z_i}{w_i}\Big)\Big)
 \exp\Big(-i(-y_1)^{-\beta}+i\la\sum_{i=2}^n b_i(v)\ta^{-p_i}z_i\Big).
\]
The strips $|u-v|<d/4$ are disjoint. Hence so are the supports of $f_v$, and
\[
 C^{-1}\ta dW\leqslant \|f_v\|_a^a\leqslant C\ta dW\quad(1\leqslant a<\infty),\qquad
 \Big|\bigcup_{v\in\mathcal{V}}\supp f_v\Big|\leqslant C(\#\mathcal{V})\ta dW\leqslant C\ta W.
\]
For $0<c\ll1$, let
\[
 x\in Q=[-ch,ch]\times\prod_{i=2}^n[-cw_i,cw_i],\qquad
 y=x-\Gamma(t),\qquad X=x_1/\ta.
\]
Whenever $|u-v|<d/4$, we have $|X|\leqslant ch/\ta\leqslant cd$ and $t=\ta(u+X)\in[\ta,2\ta]\subset(0,1)$. By the mean value theorem,
\[
 |z_i|=\big|x_i-\ta^{p_i}\big((u+X)^{p_i}-u^{p_i}\big)\big|
 \leqslant cw_i+C_i c\ta^{p_i-1}h\leqslant w_i\qquad(2\leqslant i\leqslant n),
\]
which shows that $\psi(z_i/w_i)=1$ for every $2\leqslant i\leqslant n$. Substituting $t=\ta(u+X)$ into $Tf_v(x)$ and factoring out the unimodular phase
\[
 \exp\Big(i\la\Big(\sum_{i=2}^n b_i(v)\ta^{-p_i}x_i+XP_v'(v)\Big)\Big),
\]
we obtain
\[
 |Tf_v(x)|=\ta^{-\alpha}\left|\int_{|u-v|<d/4}\eta\Big(\frac{u-v}{d}\Big)
   e^{i\la(P_v(u+X)-P_v(u)-XP_v'(v))}\,\frac{du}{(u+X)^{1+\alpha}}\right|.
\]
By our choice of $b_i(v)$, the first $n-1$ derivatives of $P_v'$ vanish at $v$, and hence Taylor's formula gives
\[
 \la\big|P_v(u+X)-P_v(u)-XP_v'(v)\big|
 =\la\Big|\int_0^X\big(P_v'(u+s)-P_v'(v)\big)\,ds\Big|
 \leqslant C\la|X|d^n\leqslant Cc.
\]
Choosing $c>0$ so small that the last phase has modulus at most $\pi/6$ and taking the real part of the integral, we find that
\[
 C^{-1}\ta^{-\alpha}d\leqslant |Tf_v(x)|\leqslant C\ta^{-\alpha}d,\qquad x\in Q,\ v\in\mathcal{V}.
\]

For independent Rademacher signs $\epsilon_v$ put
\[
 f=\sum_{v\in\mathcal V}\epsilon_v f_v,\qquad Y=|Tf|^2,\qquad \mathbb P(\epsilon_v=1)=\mathbb P(\epsilon_v=-1)=1/2.
\]
Expanding the moments on $Q$ gives
\[
 C^{-1}\ta^{-2\alpha}d\leqslant \mathbb{E}Y=\sum_{v\in\mathcal{V}}|Tf_v(x)|^2\leqslant C\ta^{-2\alpha}d,\qquad
 \mathbb{E}(Y^2)\leqslant 3(\mathbb{E}Y)^2.
\]
By Paley--Zygmund, $\mathbb P(Y\geqslant\tfrac12\mathbb E Y)\geqslant(\mathbb E Y)^2/(4\mathbb E Y^2)\geqslant1/12$. Thus
\[
 F=\{x\in Q:Y(x)\geqslant\tfrac12\mathbb E Y(x)\},\qquad \mathbb E|F|=\int_Q\mathbb P(x\in F)\,dx\geqslant |Q|/12.
\]
Fix signs with $|F|\geqslant |Q|/12$. Taking $E=\bigcup_v\supp f_v$ and $g=\chi_F\sgn(Tf)$ in \eqref{testing} gives, for $a=p,p'$,
\[
 \ta^{-\alpha}d^{1/2}hW\leqslant C\int_F|Tf|\,dx\leqslant C(\ta W)^{1/a}(hW)^{1/a'},
\]
and consequently
\[
 \ta^{\beta/a-\alpha}d^{1/2-n/a}=\ta^{-\alpha}d^{1/2}(h/\ta)^{1/a}\leqslant C.
\]
Letting $\ta\to0^+$ gives
\begin{align*}
 d=d_0&\quad\Longrightarrow\quad \beta/a-\alpha\geqslant0
     &&\Longrightarrow\quad r\leqslant 1/a,\\
 d=\ta^{\beta/(n+1)}&\quad\Longrightarrow\quad \frac{\beta}{n+1}\Big(\frac12+\frac1a\Big)-\alpha\geqslant0
     &&\Longrightarrow\quad (n+1)r\leqslant \frac12+\frac1a.
\end{align*}
Taking $a=P$ proves \eqref{strips}.

\subsection{Failure of weak type at \texorpdfstring{$p=2n$, $\beta=2n\alpha$}{p=2n, beta=2n alpha}}\label{sec:multiscale-test}

At $\beta=q\alpha$ and $a=q=2n$, $\ta^{\beta/a-\alpha}d^{1/2-n/a}=1$. We now keep $Q$ fixed and vary both $\ta$ and $d$.

\begin{prop}\label{prop:endpoint-fail}
Let $n\geqslant 3$, $q=2n$, $q'=2n/(2n-1)$ and $\beta=2n\alpha$. Then
\begin{enumerate}
\item[\textup{(i)}] $T$ fails to map $L^{q,u}(\R^n)$ boundedly into $L^{q,\infty}(\R^n)$ for any $2<u\leqslant \infty$; in particular, $T$ is not of weak type $(2n,2n)$;
\item[\textup{(ii)}] $T$ fails to map $L^{q',1}(\R^n)$ boundedly into $L^{q',v}(\R^n)$ for any $1\leqslant v<2$; in particular, $T$ is unbounded on $L^{q'}(\R^n)$;
\item[\textup{(iii)}] as $\eps\to 0^+$, the truncated operators $T_\eps$ satisfy
\[
 \|T_\eps\|_{L^q\to L^{q,\infty}}\geqslant C^{-1}\big(\log(1/\eps)\big)^{1/2-1/q}.
\]
\end{enumerate}
\end{prop}

\begin{proof}
Let $M$ be a large positive integer and fix $\kappa$ such that
\[
 1<\kappa<\frac{(n+1)(\beta+1)}{\beta+n+1}.
\]
For $M\leqslant j\leqslant \lfloor\kappa M\rfloor$, put $\ta_j=4^{-j}$ and define
\[
 h=d_0^{-n}\ta_M^{\beta+1},\qquad
 d_j=(\ta_j^{\beta+1}/h)^{1/n}\leqslant d_0,\qquad
 w_i=C\ta_M^{p_i-1}h\geqslant C\ta_j^{p_i-1}h\quad(2\leqslant i\leqslant n).
\]
We observe that $d_j\geqslant \ta_j^{\beta/(n+1)}$ for all $M\leqslant j\leqslant \lfloor\kappa M\rfloor$ once $M$ is large enough; indeed,
\[
 \frac{h}{\ta_j d_j}
 =h^{1+1/n}\ta_j^{-(\beta+n+1)/n}
 \leqslant d_0^{-n-1}4^{-\frac{M}{n}[(n+1)(\beta+1)-\kappa(\beta+n+1)]}\longrightarrow 0
 \qquad(M\to\infty).
\]
Apply Section~2.1 with $(\ta,d)=(\ta_j,d_j)$. The packets $f_{j,v}$ share the same output box $Q$, and
\[
 N=\lfloor\kappa M\rfloor-M+1,\qquad |Q|=(2c)^nhW,\qquad \supp f_{j,v}\subset\{-2\ta_j<y_1<-\ta_j\}.
\]
The strips are disjoint. For independent Rademacher signs $\epsilon_{j,v}$ let
\[
 f_N=\sum_{j=M}^{\lfloor\kappa M\rfloor} c_j\sum_{v\in\mathcal{V}_j}\epsilon_{j,v}f_{j,v},\qquad
 c_j=\ta_j^\alpha d_j^{-1/2}=\Big(\frac{h}{\ta_j}\Big)^{1/q}.
\]
For each $x\in Q$, independence and the single-scale bounds give
\[
 C^{-1}N\leqslant \mathbb{E}|Tf_N(x)|^2
 =\sum_{j=M}^{\lfloor\kappa M\rfloor}c_j^2\sum_{v\in\mathcal{V}_j}|Tf_{j,v}(x)|^2
 \leqslant CN.
\]
The fourth-moment argument of Section~2.1 gives a choice of signs with
\[
 |\{x\in Q:|Tf_N(x)|\geqslant c\sqrt N\}|\geqslant C^{-1}hW.
\]
Hence
\[
 \|Tf_N\|_{q,\infty}\geqslant C^{-1}(hW)^{1/q}N^{1/2}.
\]
Put $c_{M-1}=0$. Since the $c_j$ increase and the supports are disjoint, for $c_{j-1}\leqslant t<c_j$,
\[
 \mu_{f_N}(t)\leqslant \sum_{l=j}^{\lfloor\kappa M\rfloor}\sum_{v\in\mathcal{V}_l}|\supp f_{l,v}|
 \leqslant C\sum_{l\geqslant j}\ta_l W\leqslant C\ta_j W=ChWc_j^{-q},
\]
whereas $\mu_{f_N}(t)=0$ for $t\geqslant c_{\lfloor\kappa M\rfloor}$. Hence $\|f_N\|_{q,\infty}\leqslant C(hW)^{1/q}$ and, for $1\leqslant u<\infty$,
\[
 \|f_N\|_{q,u}^u
 \leqslant C^u(hW)^{u/q}\sum_{j=M}^{\lfloor\kappa M\rfloor}
   \int_{c_{j-1}}^{c_j}\Big(\frac{t}{c_j}\Big)^u\,\frac{dt}{t}
 \leqslant C^u(hW)^{u/q}\frac{N}{u}.
\]
Combining the upper and lower bounds shows that, for $2<u\leqslant \infty$,
\[
 \frac{\|Tf_N\|_{q,\infty}}{\|f_N\|_{q,u}}\geqslant C_u^{-1}N^{1/2-1/u}\longrightarrow\infty
 \qquad(N\to\infty),
\]
which proves (i); taking $u=q$ shows that $T$ fails to be of weak type $(q,q)$.

For (ii), assume $T:L^{q',1}\to L^{q',v}$ is bounded for some $1\leqslant v<2$. Let $1/v+1/v'=1$. By duality and H\"older's inequality in Lorentz spaces \cite{Graf}, for $f,g\in\mathscr S(\R^n)$,
\[
 |\langle Tf,g\rangle|=|\langle T(Jg),Jf\rangle|
 \leqslant C\|T(Jg)\|_{q',v}\|f\|_{q,v'}
 \leqslant C\|g\|_{q',1}\|f\|_{q,v'}.
\]
For $t>0$, \eqref{tail} gives $Tf\in L^q\cap L^\infty$, so $F=\{|Tf|>t\}$ has finite measure. As in \eqref{testing}, take $O\supset F$ open with $|O|\leqslant |F|+\rho$ and $g_\rho\in C_c^\infty$ satisfying
\[
 g_\rho\xrightarrow{L^1}\chi_F\sgn(Tf),\qquad |g_\rho|\leqslant\chi_O,\qquad \|g_\rho\|_{q',1}\leqslant(|F|+\rho)^{1/q'}.
\]
Letting $\rho\to0^+$ gives
\[
 t|F|\leqslant \int_F |Tf|\,dx\leqslant C|F|^{1/q'}\|f\|_{q,v'},
\]
and therefore $\|Tf\|_{q,\infty}\leqslant C\|f\|_{q,v'}$. Testing this inequality on $f=f_N$ contradicts (i) because $v'>2$ (including $v'=\infty$). In particular, $T$ cannot be bounded on $L^{q'}(\R^n)$, since $L^{q',1}\subset L^{q'}=L^{q',q'}$ and $q'<2$.

For (iii), take $\eps>0$ small and put
\[
 M=\Big\lfloor\kappa^{-1}\log_4\frac1{4\eps}\Big\rfloor,\qquad N\geqslant C^{-1}\log(1/\eps).
\]
For $x\in Q$,
\[
 f_{j,v}(x-\Gamma(t))\ne0\ \Longrightarrow\ 4\eps\leqslant\ta_{\lfloor\kappa M\rfloor}\leqslant\ta_j\leqslant t\leqslant 2\ta_j<1.
\]
Thus $T_\eps f_N=Tf_N$ on $Q$. The estimates with $u=q$ give (iii).
For the original exponents, let $\widetilde T$ be the operator with all the exponents divided by $p_1$. The change of variable $s=t^{p_1}$ gives
\[
 T_\eps=p_1^{-1}\widetilde T_{\eps^{p_1}},\qquad
 \log(1/\eps^{p_1})=p_1\log(1/\eps).
\]
Thus the power of $\log(1/\eps)$ in (iii) is unchanged.
\end{proof}

\section{Interior estimates and the case \texorpdfstring{$r=1/P$, $P>2n$}{r=1/P, P>2n}}\label{sec:interior}

We first decompose $T$ into dyadic pieces. Choose a real-valued function $\rho\in C^\infty(\R)$ such that $\rho(t)=1$ for $t\leqslant 1/2$ and $\rho(t)=0$ for $t\geqslant 1$, and put
\[
 \ta_j=2^{-j},\qquad \la_j=\ta_j^{-\beta}=2^{j\beta},\qquad E_j=\diag(\ta_j^{p_i})_{i=1}^n.
\]
For $0<t\leqslant 1$ and any integer $N\geqslant 0$, we have
\[
 1=1-\rho(t)+\sum_{j=0}^{N}\big[\rho(2^j t)-\rho(2^{j+1}t)\big]+\rho(2^{N+1}t).
\]
For the term $T_0$ corresponding to $1-\rho$,
\[
 \|T_0 f\|_a\leqslant\|f\|_a\int_{1/2}^1|1-\rho(t)|\,\frac{dt}{t^{1+\alpha}}\leqslant C\|f\|_a\qquad(1\leqslant a\leqslant\infty).
\]
Taking $t=\ta_j s$ in the $j$th summand gives
\[
 T^{(N)}f=T_0 f+\sum_{j=0}^N\la_j^r A_j f,
\]
where
\[
 A_j f(x)=\int_I b(s)e^{i\la_j s^{-\beta}}f(x-E_j\Gamma(s))\,ds,\qquad
 b(s)=s^{-1-\alpha}\big(\rho(s)-\rho(2s)\big),
\]
and $\supp b\subset[1/4,1]\subset I^\circ$ for a fixed compact interval $I\subset(0,\infty)$. Applying \eqref{tail} to $\rho(t/\eps)$ with $\eps=2^{-N-1}$ yields
\[
 \|(T-T^{(N)})f\|_a\leqslant C\eps^{\beta-\alpha}(\|f\|_a+\eps\|\nabla f\|_a)\longrightarrow 0
 \qquad(N\to\infty)
\]
for every $f\in\mathscr{S}(\R^n)$ and $1\leqslant a\leqslant \infty$.

We now estimate the dyadic averages $A_j$. Let $\widehat{f}(\xi)=\int_{\R^n}e^{-2\pi ix\cdot\xi}f(x)\,dx$. Taking the Fourier transform of $A_j f$ and setting $\eta=-2\pi E_j\xi/\la_j$, we have
\[
 (A_j f)^{\wedge}(\xi)=m_j(\eta)\,\widehat{f}(\xi),\qquad
 m_j(\eta)=\int_I b(s)e^{i\la_j\Phi(s,\eta)}\,ds,\qquad
 \Phi(s,\eta)=s^{-\beta}+\eta\cdot\Gamma(s).
\]
We lift $\Gamma(s)$ to $(\Gamma(s),s^{-\beta})$ and use the following lemma.

\begin{lem}\label{lem:slice}
Let $L=n$ or $n+1$ and let $\gamma:I_0\to\R^{n+1}$ be a smooth curve defined on a compact interval $I_0$ satisfying
\[
 \|\gamma\|_{C^{2(n+1)}}\leqslant C_0,\qquad
 \inf_{s\in I_0}|\gamma'(s)\wedge\cdots\wedge\gamma^{(L)}(s)|\geqslant c_0>0.
\]
Let $a_*\in C_c^\infty(I_0^\circ\times\R^{n+1})$ be supported where $c_1 R\leqslant |\zeta|\leqslant c_2 R$ for some $R\geqslant 1$ and fixed $0<c_1<c_2$, and suppose that
\begin{align*}
 |\partial_s^i\partial_\zeta^\nu a_*(s,\zeta)|&\leqslant CR^{-|\nu|}
   &&(i\in\{0,1\},\ |\nu|\leqslant n+2),\\
 \sum_{h=1}^L|\gamma^{(h)}(s)\cdot\zeta|&\geqslant C^{-1}R
   &&((s,\zeta)\in\supp a_*).
\end{align*}
For each fixed $\zeta_{n+1}\in\R$, let $M_{\zeta_{n+1}}$ denote the Fourier multiplier operator on $\R^n$ with symbol
\[
 m(\zeta')=\int_{I_0}e^{-2\pi i\gamma(s)\cdot(\zeta',\zeta_{n+1})}
   a_*(s,\zeta',\zeta_{n+1})\,ds.
\]
Then, for $2(L-1)<a<\infty$, we have uniformly in $\zeta_{n+1}\in\R$,
\[
 \|M_{\zeta_{n+1}}\|_{L^a(\R^n)\to L^a(\R^n)}\leqslant C_a R^{-1/a}.
\]
\end{lem}

\begin{proof}
Consider first the multiplier operator $\widetilde{M}$ on $\R^{n+1}$ obtained by letting the last frequency variable $\zeta_{n+1}$ vary freely, with symbol
\[
 \widetilde{m}(\zeta)=\int_{I_0}e^{-2\pi i\gamma(s)\cdot\zeta}a_*(s,\zeta)\,ds.
\]
Rescale $I_0$ to $[-1,1]$ and partition the frequency support smoothly into $O(1)$ annuli
\[
 2^{k-1}\leqslant|\zeta|\leqslant2^{k+1},\qquad c_1 R/2\leqslant2^k\leqslant2c_2R.
\]
On each annulus the hypotheses give the symbol and curvature conditions of Ko, Lee and Oh \cite[Theorem~4.1]{KLO}. For bounded $R$, Fourier inversion with $n+2$ derivatives suffices. Hence
\[
 \|\widetilde{M}\|_{L^a(\R^{n+1})\to L^a(\R^{n+1})}\leqslant C_a R^{-1/a}.
\]

Fix $\zeta_{n+1}$. Since $\widetilde m\in C_c^\infty$,
\[
 K=\check{\widetilde m}\in L^1(\R^{n+1}),\qquad \check m(y)=\int_{\R} K(y,t)e^{-2\pi it\zeta_{n+1}}\,dt.
\]
For $0\ne\varphi\in C_c^\infty(\R)$, $f\in\mathscr S(\R^n)$ and $H>0$, put
\[
 \varphi_H(z)=e^{2\pi i\zeta_{n+1}z}\varphi(z/H),\qquad
 F_H(y,z)=f(y)\varphi_H(z).
\]
By the formula for $\check{m}$, the Minkowski inequality and a change of variables,
\[
 H^{-1/a}\big\|\widetilde{M}F_H-(M_{\zeta_{n+1}}f)\otimes\varphi_H\big\|_{L^a(\R^{n+1})}
 \leqslant \|f\|_a\int_{\R^{n+1}}|K(y,t)|\,\|\varphi(\cdot-t/H)-\varphi\|_a\,dy\,dt,
\]
which tends to $0$ as $H\to\infty$ by continuity of translations in $L^a(\R)$ and the dominated convergence theorem. Consequently,
\[
 \|M_{\zeta_{n+1}}f\|_a\|\varphi\|_a
 =\lim_{H\to\infty}H^{-1/a}\|\widetilde{M}F_H\|_{L^a(\R^{n+1})}
 \leqslant \|\widetilde{M}\|_{L^a(\R^{n+1})\to L^a(\R^{n+1})}\|f\|_a\|\varphi\|_a,
\]
and dividing by $\|\varphi\|_a$ yields the lemma.
\end{proof}

To apply Lemma~\ref{lem:slice} with $L=n+1$, observe that for any distinct nonzero real numbers $a_1,\ldots,a_N$ and $s>0$, factoring out powers of $s$ from $(s^{a_i})^{(h)}=(a_i)_h s^{a_i-h}$ gives the generalized Vandermonde identity
\begin{equation}\label{eq:vandermonde}
 \det\big((s^{a_i})^{(h)}\big)_{1\leqslant i,h\leqslant N}
 =s^{\sum_{i=1}^N a_i-N(N+1)/2}\Big(\prod_{i=1}^N a_i\Big)
  \prod_{1\leqslant i<l\leqslant N}(a_l-a_i)\ne 0.
\end{equation}
Taking $a_i=p_i$ ($1\leqslant i\leqslant n$) and $a_{n+1}=-\beta$, we see that the matrix with columns $\gamma'(s),\ldots,\gamma^{(n+1)}(s)$ has a uniformly bounded inverse on $I$, where $\gamma(s)=(\Gamma(s),s^{-\beta})$. Fix $r_0$ satisfying
\[
 0<r_0<\min\left\{1,\ \frac{\min_{s\in I}\beta s^{-\beta-1}}{2\max_{s\in I}|\Gamma'(s)|}\right\}.
\]
Choose $\theta_{-1}\in C_c^\infty(\R^n)$ supported in $|\eta|\leqslant r_0$ and equal to one for $|\eta|\leqslant r_0/2$. Put
\[
 \theta_k(\eta)=\theta_{-1}(2^{-k-1}\eta)-\theta_{-1}(2^{-k}\eta)\quad(k\geqslant0),\qquad\sum_{k\geqslant-1}\theta_k=1.
\]
For $k\geqslant0$, we have
\[
 \supp\theta_k\subset\{r_0 2^{k-1}\leqslant |\eta|\leqslant r_0 2^{k+1}\},\qquad
 |\partial^\nu\theta_k(\eta)|\leqslant C_\nu 2^{-k|\nu|}.
\]
Define $S_{jk}$ by $(S_{jk}f)^\wedge(\xi)=\theta_k(\eta)m_j(\eta)\widehat{f}(\xi)$ for $k\geqslant -1$. Consider first $k\geqslant 0$. Under the dilation $x=E_j y$, the dual frequency becomes $\zeta'=E_j\xi$. Choose $0<c<1/4$ and $\chi_1\in C_c^\infty((-2,2))$ equal to one on $[-1,1]$, and set
\[
 a_*(s,\zeta',\zeta_{n+1})=b(s)\theta_k(-2\pi\zeta'/\la_j)
 \chi_1\Big(\frac{2\pi\zeta_{n+1}+\la_j}{c2^k\la_j}\Big).
\]
For $\zeta_{n+1}=-\la_j/(2\pi)$,
\[
 -2\pi\gamma(s)\cdot(\zeta',\zeta_{n+1})=-2\pi\Gamma(s)\cdot E_j\xi+\la_j s^{-\beta}=\la_j\Phi(s,\eta).
\]
With $R=2^k\la_j$, the chain rule and \eqref{eq:vandermonde} give on $\supp a_*$
\[
 C^{-1}R\leqslant |\zeta|\leqslant CR,\qquad
 |\partial_s^i\partial_\zeta^\nu a_*|\leqslant C_\nu R^{-|\nu|}\quad(i\in\{0,1\}),\qquad
 \sum_{h=1}^{n+1}|\gamma^{(h)}(s)\cdot\zeta|\geqslant C^{-1}R.
\]
Since invertible linear changes of variables preserve $L^a$ operator norms, Lemma~\ref{lem:slice} gives
\begin{equation}\label{slice}
 \|S_{jk}\|_{L^a\to L^a}\leqslant C_a(2^k\la_j)^{-1/a}\qquad(k\geqslant 0,\ 2n<a<\infty).
\end{equation}
On the other hand, for $\eta\in\supp\theta_{-1}$, our choice of $r_0$ ensures that $|\partial_s\Phi(s,\eta)|\geqslant \frac12\min_{s\in I}\beta s^{-\beta-1}>0$. Integrating by parts $M$ times and applying Plancherel's theorem, together with Young's convolution inequality, we obtain
\[
 \|S_{j,-1}\|_{L^2\to L^2}=\|\theta_{-1}m_j\|_\infty\leqslant C_M\la_j^{-M},\qquad
 \|S_{j,-1}\|_{L^\infty\to L^\infty}\leqslant \|\check{\theta}_{-1}\|_1\|b\|_1.
\]
Interpolation, starting with arbitrarily many integrations by parts, gives
\[
 \|S_{j,-1}\|_{L^a\to L^a}\leqslant C_{a,M}\la_j^{-M}\qquad(2\leqslant a<\infty,\ M>0).
\]
By bounded overlap, $\sum_{k\geqslant-1}S_{jk}f=A_j f$ in $L^2$ for $f\in\mathscr S(\R^n)$. Any $L^a$ limit thus equals $A_j f$.

To bound $\|A_j\|_{L^2\to L^2}$, we apply \eqref{eq:vandermonde} first to $\gamma$ and then to $\Gamma$ to find a large constant $R_0\geqslant 1$ such that
\[
 \sum_{h=1}^{n+1}|\partial_s^h\Phi(s,\eta)|\geqslant C^{-1}(1+|\eta|)\quad(\eta\in\R^n),\qquad
 \sum_{h=1}^n|\partial_s^h\Phi(s,\eta)|\geqslant C^{-1}|\eta|\quad(|\eta|\geqslant R_0)
\]
for $s\in I$. Uniform derivative bounds for $\Phi/(1+|\eta|)$ give a partition into $O(1)$ intervals, on each of which some $h$ satisfies
\[
 |\partial_s^h\Phi|\geqslant C^{-1}(1+|\eta|),\qquad 1\leqslant h\leqslant n+1.
\]
By integration by parts for $h=1$ and van der Corput for $h\geqslant2$, $|m_j(\eta)|\leqslant C\la_j^{-1/(n+1)}$. Plancherel, the estimate for $S_{j,-1}$ and \eqref{slice} for $k\geqslant0$ give
\[
 \|A_j\|_{L^2\to L^2}\leqslant C\la_j^{-1/(n+1)},\qquad
 \|A_j\|_{L^a\to L^a}\leqslant \sum_{k\geqslant -1}\|S_{jk}\|_{L^a\to L^a}\leqslant C_a\la_j^{-1/a}
 \quad(q=2n<a<\infty).
\]
For $2\leqslant p\leqslant q$, write $1/p=(1-t)/2+t/a$. Given $\delta>0$, choose $a>q$ sufficiently close to $q=2n$ so that
\[
 \frac{1/2+1/p}{n+1}-\Big(\frac{1-t}{n+1}+\frac{t}{a}\Big)
 =\frac{t}{n+1}\Big(\frac12-\frac{n}{a}\Big)<\delta.
\]
Interpolating the preceding two estimates and retaining the $L^p$ bound for $p>q$, we obtain
\[
 \|A_j\|_{L^p\to L^p}\leqslant C_{p,\delta}
 \begin{cases}
   \la_j^{-(1/2+1/p)/(n+1)+\delta},& 2\leqslant p\leqslant q,\\
   \la_j^{-1/p},& q<p<\infty.
 \end{cases}
\]
For $p\geqslant2$ and $(r,1/p)\in\mathcal R_n^\circ$, take $0<2\delta<\min\{1/p,(1/2+1/p)/(n+1)\}-r$. Then
\[
 \|Tf\|_p\leqslant\|T_0 f\|_p+\sum_{j\geqslant0}\la_j^r\|A_j f\|_p
 \leqslant C\Big(1+\sum_{j\geqslant0}\la_j^{-\delta}\Big)\|f\|_p\leqslant C'\|f\|_p.
\]
The case $1<p<2$ follows from $T^*=JTJ$.

\subsection{The case \texorpdfstring{$r=1/p$, $p>2n$}{r=1/p, p>2n}}\label{annsum}

Along the boundary segment $r=1/p$ with $p>2n$, the factor $\la_j^{1/p}$ cancels the decay in \eqref{slice}. To sum over $j$, we establish the following vector-valued estimate via an anisotropic sharp maximal function.

\begin{prop}\label{prop:sharp}
Let $k\geqslant 0$ and $1<a<p<\infty$. For $j\geqslant 0$ and $\eta=-2\pi E_j\xi/\la_j$, let $S_j$ be given by
\[
 (S_j f)^\wedge(\xi)=\widetilde{\theta}_{j,k}(\eta)m_j(\eta)\widehat{f}(\xi),
\]
where $\supp\widetilde{\theta}_{j,k}\subset\{c_1 2^k\leqslant |\eta|\leqslant c_2 2^k\}$ and $|\partial^\nu\widetilde{\theta}_{j,k}|\leqslant C_\nu 2^{-k|\nu|}$ uniformly in $j,k$ for fixed $0<c_1<c_2$. If $\|S_j\|_{L^a\to L^a}\leqslant C(2^k\la_j)^{-1/a}$ uniformly in $j,k$, then
\begin{equation}\label{sharp}
 \Big\|\sum_j\la_j^{1/p}|S_j f_j|\Big\|_p
 \leqslant C2^{-k/p}\Big(\sum_j\|f_j\|_p^p\Big)^{1/p}.
\end{equation}
\end{prop}

\begin{proof}
Write $D_j=2^{-k}\la_j^{-1}E_j=\diag(\delta_{j,i})_{i=1}^n$ with $\delta_{j,i}=2^{-k-j(\beta+p_i)}$. By Fourier inversion and a change of variables, the convolution kernel $k_j$ of the multiplier $\widetilde{\theta}_{j,k}(-2\pi E_j\xi/\la_j)$ satisfies
\[
 |k_j(x)|\leqslant C_M|\det D_j|^{-1}\big(1+|D_j^{-1}x|\big)^{-M}
\]
for every $M>0$, so $\|S_j\|_{L^\infty\to L^\infty}\leqslant C$, and interpolation with the $L^a$ bound yields $\|S_j\|_{L^p\to L^p}\leqslant C(2^k\la_j)^{-1/p}$.

For $R=2^jt\geqslant1$, tile $\R^n$ by translates of an axis-parallel rectangle $Q$, half-open in each coordinate, with
\[
 \ell_i(Q)=2^{-k}t^{\beta+p_i}=\delta_{j,i}R^{\beta+p_i},\qquad U=3Q-E_j\Gamma(I).
\]
Let $N_i$ count grid hyperplanes normal to the $i$th axis met by $E_j\Gamma(I)$. Each coordinate increases, so at most $1+\sum_i N_i$ boxes are met. Adding $3Q$ to each reflected box gives
\[
 N_i\leqslant1+C\ta_j^{p_i}/\ell_i(Q),\qquad |U|\leqslant 4^n |Q|\Big(1+\sum_i N_i\Big).
\]
Hence
\[
 \frac{|U|}{|Q|}\leqslant C\Big(1+\sum_{i=1}^n\frac{\ta_j^{p_i}}{\delta_{j,i}R^{\beta+p_i}}\Big)
 =C\Big(1+\sum_{i=1}^n 2^k\la_j R^{-\beta-p_i}\Big)
 \leqslant C(1+2^k\la_j R^{-\beta-1}).
\]
Split $h=h\chi_U+h\chi_{U^c}$. By H\"older's inequality and the assumed $L^a$ bound on $S_j$,
\[
\begin{aligned}
 \frac{1}{|Q|}\int_Q |S_j(h\chi_U)|\,dx
 &\leqslant \Big(\frac{1}{|Q|}\int_Q |S_j(h\chi_U)|^a\,dx\Big)^{1/a}\\
 &\leqslant C\Big((2^k\la_j)^{-1}\frac{|U|}{|Q|}\Big)^{1/a}\|h\|_\infty
  \leqslant C\big(\la_j^{-1}+R^{-\beta-1}\big)^{1/a}\|h\|_\infty.
\end{aligned}
\]
On the other hand, if $x\in Q$, $s\in I$ and $x-y-E_j\Gamma(s)\notin U$, then $x-y\notin 3Q$, whence $|D_j^{-1}y|\geqslant C^{-1}R^{\beta+1}$. Integrating the kernel estimate for $k_j$ gives
\[
 \sup_{x\in Q}|S_j(h\chi_{U^c})(x)|
 \leqslant C_M\|h\|_\infty\int_{|z|\geqslant C^{-1}R^{\beta+1}}(1+|z|)^{-M-n-1}\,dz
 \leqslant C_M R^{-M(\beta+1)}\|h\|_\infty.
\]
Choosing $M$ sufficiently large and adding the two estimates, we obtain
\begin{equation}\label{eq:large-rect}
 \frac{1}{|Q|}\int_Q |S_j h|\,dx\leqslant C\big(\la_j^{-1}+R^{-\beta-1}\big)^{1/a}\|h\|_\infty
 \qquad(R=2^j t\geqslant 1).
\end{equation}

Next, for each $L\in\Z$, let $\cD_L$ denote the dyadic grid of half-open axis-parallel rectangles of side lengths $2^{-k+\lfloor L(\beta+p_i)\rfloor}$ ($1\leqslant i\leqslant n$), and set $\cD=\bigcup_{L\in\Z}\cD_L$. The grids $\cD_L$ are nested, and the measure ratio between consecutive generations is at most $D_0=2^{\sum_{i=1}^n\lceil\beta+p_i\rceil}$. Define
\[
 M_\cD F(x)=\sup_{L\in\Z}\mathbb{E}_L|F|(x),\qquad
 F_\cD^\#(x)=\sup_{L\in\Z}\mathbb{E}_L|F-\mathbb{E}_L F|(x),
\]
where $x\in Q_L(x)\in\cD_L$ and
\[
 \mathbb E_L g(x)=\frac1{|Q_L(x)|}\int_{Q_L(x)}g,\qquad F_Q=\frac1{|Q|}\int_Q F.
\]
For $F\in L^p$, the strong maximal operator $\mathcal M$ gives
\[
 M_\cD F\leqslant\mathcal M F\in L^p,\qquad \|\mathbb E_L|F|\|_\infty\leqslant |Q_L|^{-1/p}\|F\|_p\to0\quad(L\to\infty).
\]
Selecting maximal rectangles and comparing with their parents gives
\[
 \{M_\cD F>u\}=\bigsqcup_Q Q,\qquad u<\frac1{|Q|}\int_Q|F|\leqslant D_0u.
\]
For $F\in L^1$ this gives $u|\{M_\cD F>u\}|\leqslant\|F\|_1$. By approximation and localization, $\mathbb E_L F\to F$ a.e. as $L\to-\infty$. Moreover,
\[
 \inf_Q F_\cD^\#\leqslant\delta u\quad\Longrightarrow\quad \int_Q|F-F_Q|\leqslant\delta u|Q|.
\]
Any grid rectangle meeting such a $Q$ with average of $|F|$ above $2D_0u$ lies in $Q$ by maximality. Hence
\[
 |\{x\in Q:M_\cD F(x)>2D_0 u\}|
 \leqslant \big|\{x\in\R^n:M_\cD((F-F_Q)\chi_Q)(x)>D_0 u\}\big|
 \leqslant \frac{\delta}{D_0}|Q|.
\]
Summing over all maximal rectangles $Q$ gives
\[
 |\{M_\cD F>2D_0 u\}|\leqslant |\{F_\cD^\#>\delta u\}|+\frac{\delta}{D_0}|\{M_\cD F>u\}|
 \qquad(u>0).
\]
Integrating against $pu^{p-1}\,du$ gives
\[
 \big((2D_0)^{-p}-\delta/D_0\big)\|M_\cD F\|_p^p\leqslant \delta^{-p}\|F_\cD^\#\|_p^p.
\]
Choose $0<\delta<D_0(2D_0)^{-p}$. Then $\|F\|_p\leqslant\|M_\cD F\|_p\leqslant C\|F_\cD^\#\|_p$.

Apply this to a finite sum $F=\sum_j\la_j^{1/p}|S_jf_j|$. For $l=j+L$, take $\widetilde Q_L$ concentric with $Q_L(x)$ and
\[
 \ell_i(\widetilde Q_L)=2^{-k+L(\beta+p_i)}=\delta_{j,i}2^{l(\beta+p_i)},\qquad |\widetilde Q_L|\leqslant2^n |Q_L|.
\]

(i) When $l\leqslant 0$, dilating a fixed smooth cutoff produces a multiplier supported in $|D_j\xi|\leqslant C$ whose kernel $K_j$ satisfies $S_j f_j=K_j*S_j f_j$ and
\[
 |\partial_i K_j(y-z)|\leqslant C_M\delta_{j,i}^{-1}|\det D_j|^{-1}\big(1+|D_j^{-1}(x-z)|\big)^{-M}
 \qquad(y\in\widetilde{Q}_L).
\]
Summing over dyadic dilates of the rectangle of sides $\delta_{j,i}$ with $M>n$ gives $\sup_{y\in\widetilde{Q}_L}|\partial_i S_j f_j(y)|\leqslant C\delta_{j,i}^{-1}\mathcal{M}(S_j f_j)(x)$, and the mean value theorem yields
\[
 \mathbb{E}_L\big||S_j f_j|-\mathbb{E}_L|S_j f_j|\big|(x)\leqslant C2^{l(\beta+1)}\mathcal{M}(S_j f_j)(x).
\]

(ii) When $L\leqslant 0$ and $1\leqslant l\leqslant j$, the mean oscillation on $Q_L(x)$ is at most $2B_{jl}f_j(x)$, where $B_{jl}h=\mathbb{E}_{l-j}|S_j h|$. The $L^a$ bound for $S_j$ and \eqref{eq:large-rect} on $\widetilde{Q}_L$ with $R=2^l$ give
\[
 \|B_{jl}\|_{L^a\to L^a}\leqslant C(2^k\la_j)^{-1/a},\qquad
 \|B_{jl}\|_{L^\infty\to L^\infty}\leqslant C(\la_j^{-1}+2^{-l(\beta+1)})^{1/a}\leqslant C2^{-l\beta/a}.
\]

(iii) When $L\geqslant 1$, put $B_j^* h=\sup_{L\geqslant 1}\mathbb{E}_L|S_j h|\leqslant M_\cD(S_j h)$. Using \eqref{eq:large-rect} with $R=2^{j+L}>2^j$, we have
\[
 \|B_j^*\|_{L^a\to L^a}\leqslant C(2^k\la_j)^{-1/a},\qquad
 \|B_j^*\|_{L^\infty\to L^\infty}\leqslant C2^{-j\beta/a}.
\]

Set $\sigma=\beta(1/a-1/p)>0$. By the Marcinkiewicz interpolation theorem in (ii) and (iii),
\[
 \la_j^{1/p}\|B_{jl}\|_{L^p\to L^p}\leqslant C2^{-k/p-l\sigma},\qquad
 \la_j^{1/p}\|B_j^*\|_{L^p\to L^p}\leqslant C2^{-k/p-j\sigma}.
\]
Since $j=l-L$, for each fixed $l$ in (i) and (ii) the supremum over $L$ is dominated by the $\ell^p$ norm in $j$, while in (iii) the supremum over $L\geqslant 1$ has already been taken inside $B_j^*$. Consequently,
\begin{align*}
 F_\cD^\#(x)&\leqslant C\sum_{l\leqslant 0}2^{l(\beta+1)}\Big(\sum_j\la_j|\mathcal{M}(S_j f_j)(x)|^p\Big)^{1/p}\\
 &\quad+C\sum_{l\geqslant 1}\Big(\sum_{j\geqslant l}\la_j|B_{jl}f_j(x)|^p\Big)^{1/p}
  +C\sum_{j\geqslant 0}\la_j^{1/p}B_j^* f_j(x).
\end{align*}
Taking $L^p$ norms, invoking the $L^p$ boundedness of $\mathcal{M}$ and H\"older's inequality in $j$ for the third sum, we obtain
\[
 \|F\|_p\leqslant C2^{-k/p}\Big(\sum_j\|f_j\|_p^p\Big)^{1/p}
 \bigg[\sum_{l\leqslant 0}2^{l(\beta+1)}+\sum_{l\geqslant 1}2^{-l\sigma}
 +\Big(\sum_{j\geqslant 0}2^{-j\sigma p'}\Big)^{1/p'}\bigg],
\]
and \eqref{sharp} follows by monotone convergence.
\end{proof}

Let $r=1/p$, $2n<a<p$. For $k\geqslant0$ choose a smooth $\widetilde\theta_k$ equal to one on $\supp\theta_k$ with
\[
 \supp\widetilde\theta_k\subset\{r_0 2^{k-2}\leqslant|\eta|\leqslant r_0 2^{k+2}\},\qquad |\partial^\nu\widetilde\theta_k|\leqslant C_\nu 2^{-k|\nu|}.
\]
With this cutoff we have
\[
 \widehat{f_{j,k}}(\xi):=\widetilde\theta_k(\eta)\widehat f(\xi)\qquad\Longrightarrow\qquad S_{jk}f_{j,k}=S_{jk}f.
\]
Since $|E_{j+1}\xi|/\la_{j+1}\leqslant 2^{-1-\beta}|E_j\xi|/\la_j$, we have
\[
 \#\big\{j\geqslant 0:-2\pi E_j\xi/\la_j\in\supp\widetilde{\theta}_k\big\}\leqslant C.
\]
By Plancherel and the uniform $L^1$ bounds for the cutoff kernels,
\[
 \sum_j\|f_{j,k}\|_2^2\leqslant C\|f\|_2^2,\qquad \sup_j\|f_{j,k}\|_\infty\leqslant C\|f\|_\infty.
\]
Interpolating $f\mapsto(f_{j,k})_j$ gives $\sum_j\|f_{j,k}\|_p^p\leqslant C\|f\|_p^p$. Apply Proposition~\ref{prop:sharp} with $S_j=S_{jk}$, $f_j=f_{j,k}$. By \eqref{slice} and the rapid decay for $S_{j,-1}$,
\[
 \|T^{(N)}f\|_p\leqslant C\Big(1+\sum_{k\geqslant 0}2^{-k/p}+\sum_{j\geqslant 0}\la_j^{1/p-1}\Big)\|f\|_p
 \leqslant C\|f\|_p.
\]
Letting $N\to\infty$ proves $L^p$ boundedness for $r=1/p$, $p>2n$, and duality gives the case $r=1-1/p$, $1<p<2n/(2n-1)$.

\section{Decomposition of the multiplier near the critical curve}\label{geom}

For $v\in I$, the equations $\partial_s^h\Phi(v,\eta)=0$ $(1\leqslant h\leqslant n)$ are equivalent to
\[
 \sum_{i=1}^n(p_i)_h\,\eta_i v^{\beta+p_i}=-(-\beta)_h\qquad(1\leqslant h\leqslant n).
\]
By Cramer's rule and \eqref{eq:vandermonde} with $N=n$, $s=1$,
\[
 \eta=\Sigma(v)=\big(c_i v^{-\beta-p_i}\big)_{i=1}^n,\qquad
 c_i=\frac{\beta}{p_i}\prod_{l\ne i}\frac{-\beta-p_l}{p_i-p_l}\ne 0.
\]
By \eqref{eq:vandermonde} with $N=n+1$ and compactness of $I$,
\[
 |\partial_s^{n+1}\Phi(v,\Sigma(v))|
 =\sum_{h=1}^{n+1}|\gamma^{(h)}(v)\cdot(\Sigma(v),1)|\geqslant C^{-1},\qquad
 C^{-1}\leqslant |\Sigma_i'(v)|,\,|\Gamma_i'(v)|\leqslant C\quad(1\leqslant i\leqslant n).
\]

\subsection{Estimates away from the critical curve}

Choose $\Theta\in C_c^\infty(\R^n)$ supported in the charts of Section~4.2 and equal to one near $\Sigma(\supp b)$. Decreasing $r_0$ so that $\supp\Theta\subset\{|\eta|>r_0\}$, put
\[
 (S_{jk}^{(0)}f)^\wedge(\xi)=(1-\Theta(\eta))\theta_k(\eta)m_j(\eta)\widehat{f}(\xi),\qquad
 A_j^{(0)}=\sum_{k\geqslant 0}S_{jk}^{(0)}.
\]
Only finitely many $\supp\theta_k$ meet $\supp\nabla\Theta$. Hence
\[
 |\partial^\nu((1-\Theta)\theta_k)|\leqslant C_\nu 2^{-k|\nu|}.
\]
For $s\in\supp b$ and $\eta\in\supp((1-\Theta)\theta_k)$, compactness for bounded $k$ and Section~\ref{sec:interior} for large $k$ give
\[
 \sum_{h=1}^n|\partial_s^h\Phi(s,\eta)|\geqslant C^{-1}|\eta|\geqslant C^{-1}2^k,\qquad
 |\gamma'(s)\wedge\cdots\wedge\gamma^{(n)}(s)|\geqslant |\det[\Gamma'(s),\ldots,\Gamma^{(n)}(s)]|\geqslant C^{-1}.
\]
Setting $\zeta'=E_j\xi$, we see that if $|2\pi\zeta_{n+1}+\la_j|\leqslant 2c2^k\la_j$ with $c>0$ sufficiently small, then
\[
 2\pi\sum_{h=1}^n|\gamma^{(h)}(s)\cdot\zeta|
 \geqslant \la_j\sum_{h=1}^n|\partial_s^h\Phi(s,\eta)|-Cc2^k\la_j\geqslant C^{-1}2^k\la_j.
\]
Fix $\eta\in\supp((1-\Theta)\theta_k)$ and put $\phi(s)=2^{-k}\Phi(s,\eta)$. By the support condition on $\theta_k$ and the lower bound above,
\[
 \max_{1\leqslant h\leqslant n+1}\|\phi^{(h)}\|_{L^\infty(I)}\leqslant M,\qquad
 \max_{1\leqslant h\leqslant n}|\phi^{(h)}(s)|\geqslant c
 \quad(s\in\supp b),
\]
with $M,c$ independent of $k,\eta$. Divide $I$ into a fixed number of intervals $J$ of length at most $c/(2M)$. On each contributing $J$ choose $s_0$ and $1\leqslant h\leqslant n$ so that
\[
 s_0\in J\cap\supp b,\quad |\phi^{(h)}(s_0)|\geqslant c
 \quad\Longrightarrow\quad
 \inf_{s\in J}|\phi^{(h)}(s)|\geqslant c-M|J|\geqslant c/2.
\]
Integration by parts for $h=1$, van der Corput's lemma for $h\geqslant 2$ and Plancherel's theorem give the first bound below. For the second, apply Lemma~\ref{lem:slice} with $L=n$ to $(1-\Theta(-2\pi\zeta'/\la_j))a_*$ of Section~\ref{sec:interior}. We obtain
\[
 \|S_{jk}^{(0)}\|_{L^2\to L^2}\leqslant C(2^k\la_j)^{-1/n},\qquad
 \|S_{jk}^{(0)}\|_{L^a\to L^a}\leqslant C_a(2^k\la_j)^{-1/a}\quad\big(2(n-1)<a<\infty\big).
\]
Let $2(n-1)<a<q=2n$. By Section~3.1,
\[
 S_{jk}^{(0)}f_{j,k}=S_{jk}^{(0)}f,\qquad
 \sum_j\|f_{j,k}\|_q^q\leqslant C\|f\|_q^q.
\]
Proposition~\ref{prop:sharp} and summation in $k$ give
\[
 \Big\|\sum_j\la_j^{1/q}S_{jk}^{(0)}f\Big\|_q\leqslant C2^{-k/q}\|f\|_q,\qquad
 \Big\|\sum_j\la_j^{1/q}A_j^{(0)}f\Big\|_q\leqslant C\|f\|_q.
\]
For $1/p=(1-t)/2+t/q$, $0\leqslant t<1$, interpolation gives
\[
 \la_j^{(1/2+1/p)/(n+1)}\|S_{jk}^{(0)}\|_{L^p\to L^p}
 \leqslant C2^{-k(\frac{1-t}{n}+\frac{t}{q})}\la_j^{-\frac{1-t}{n(n+1)}}.
\]
On $(n+1)r=1/2+1/p$ the sum in $j,k$ converges since
\[
 \frac{1-t}{n}+\frac{t}{q}-r=\frac{1-t}{n(n+1)}>0.
\]

\subsection{Decomposition near the critical curve}

Cover $\Sigma(\supp b)$ by finitely many neighborhoods compactly contained in larger charts. Since $\partial_s^{n+1}\Phi(v,\Sigma(v))\ne0$, the implicit function theorem gives the coordinates
\[
 \partial_s^n\Phi\big(v_*(\eta),\eta\big)=0,\qquad
 z_h(\eta)=\partial_s^h\Phi\big(v_*(\eta),\eta\big)\quad(1\leqslant h<n).
\]
By \eqref{eq:vandermonde} the inverse is smooth and given by
\[
 [\Gamma'(v_*),\ldots,\Gamma^{(n)}(v_*)]^t\eta
 =(z_1,\ldots,z_{n-1},0)^t-\big((-\beta)_h v_*^{-\beta-h}\big)_{h=1}^n.
\]
Localize to one chart by a smooth partition of unity. For $\la=\la_j$ and $\ell=0,1,\ldots$, put
\begin{equation}\label{parameters}
 d=2^\ell\la^{-1/(n+1)},\qquad
 m=\la d^n,\qquad
 \Lambda=\la d^{n+1}=md=2^{(n+1)\ell}.
\end{equation}
Fix $\chi\in C_c^\infty((-2,2))$ equal to one on $[-1,1]$ and $\psi\in C_c^\infty(\R)$ satisfying $\sum_{k\in\Z}\psi(t-k)=1$. For $d<c_0$, we multiply the chart cutoff by
\[
 \psi\Big(\frac{v_*-v}{d}\Big)
 \begin{cases}
   \Upsilon(z;d),& \ell=0,\\
   \Upsilon(z;d)-\Upsilon(z;d/2),& \ell\geqslant 1,
 \end{cases}
 \qquad v\in d\Z,\qquad
 \Upsilon(z;d)=\prod_{h=1}^{n-1}\chi\Big(\frac{z_h}{d^{n+1-h}}\Big).
\]
On the support of this cutoff, called a cap of width $d$ and center $v$,
\[
 |v_*(\eta)-v|\leqslant Cd,\qquad
 \frac{|z_h(\eta)|}{d^{n+1-h}}\leqslant 2\quad(1\leqslant h<n),\qquad
 \max_{1\leqslant h<n}\frac{|z_h(\eta)|}{d^{n+1-h}}\geqslant 2^{-n}\quad(\ell\geqslant 1),
\]
since $\max_h |z_h|/d^{n+1-h}<2^{-n}$ implies $\Upsilon(z;d)=\Upsilon(z;d/2)=1$.

Choose $K=K(n)\geqslant 2$ and $H_0=H_0(K)$ as in Section~\ref{products}, then $C_1>\sup_{\supp\psi}|t|$ as in Lemma~\ref{one}, and finally $c_0>0$ small. Since $\supp b\subset I^\circ$, in each larger chart we can take a closed $I_0\subset I^\circ$ with
\[
 v_*\in J,\quad |J|\leqslant H_0/2,\quad 2c_0<H_0,\quad
 J+[-C_1c_0,C_1c_0]\subset I_0^\circ,\quad |I_0|=H_0.
\]
Decreasing $c_0$ and shrinking $\supp\Theta$, we have
\[
 C^{-1}\leqslant v+dt\leqslant C\quad(|t|\leqslant 2C_1+1),\qquad
 |z_h|\leqslant(c_0/2)^{n+1-h}\quad(1\leqslant h<n).
\]

The finitely many $j$ with $\la_j^{-1/(n+1)}\geqslant c_0$ give finite measures. Otherwise let $d_*$ be the largest width in \eqref{parameters} below $c_0$. Then
\[
 c_0/2\leqslant d_*<c_0,\qquad \Upsilon(z;d_*)=1,\qquad
 \sum_{v\in d\Z}\psi((v_*-v)/d)=1.
\]
Write $S_{jdv}$ for the cap piece of $A_j$, without $\la_j^r$. Summing in $v$, telescoping in $\ell$ and summing over charts recovers the $\Theta$ part of $A_j$. Put
\[
 A=\big[d\Gamma'(v),\,d^2\Gamma''(v),\,\ldots,\,d^n\Gamma^{(n)}(v)\big].
\]
Since $\partial_s^n\Phi(v_*,\eta)=0$, expanding $\partial_s^h\Phi(v,\eta)$ about $v_*$ for $1\leqslant h\leqslant n$ yields
\[
 |\partial_s^h\Phi(v,\eta)|\leqslant C\sum_{a=h}^{n-1}d^{n+1-a}|v-v_*|^{a-h}+C|v-v_*|^{n+1-h}
 \leqslant Cd^{n+1-h}.
\]
Subtracting $\partial_s^h\Phi(v,\Sigma(v))=0$ and putting $\omega=d^{-n-1}A^t(\eta-\Sigma(v))$, we obtain
\begin{equation}\label{cap}
 \big|(\eta-\Sigma(v))\cdot\Gamma^{(h)}(v)\big|\leqslant Cd^{n+1-h}\quad(1\leqslant h\leqslant n),\qquad
 |\omega|\leqslant C.
\end{equation}
Under the rescaling $s=v+dt$, define
\[
 H(t)=A^{-1}\big(\Gamma(v+dt)-\Gamma(v)\big),\qquad
 F(t)=d^{-n-1}\big(\Phi(v+dt,\Sigma(v))-\Phi(v,\Sigma(v))\big),
\]
and write $\mu(t)=(t,t^2/2!,\ldots,t^n/n!)$. By Taylor's formula and $\|A^{-1}\|\leqslant Cd^{-n}$, for $|t|\leqslant 2C_1+1$ we have
\begin{align*}
 d^{-n-1}\big(\Phi(v+dt,\eta)-\Phi(v,\eta)\big)&=F(t)+\omega\cdot H(t),\\
 |\partial_t^a(H(t)-\mu(t))|&\leqslant C_a d^{-n}
 \begin{cases}
   d^{n+1},& 0\leqslant a\leqslant n,\\
   d^a,& a>n,
 \end{cases}
\end{align*}
By the order of vanishing at $v$ and \eqref{cap},
\[
 \|H-\mu\|_{C^k}\leqslant C_kd,\qquad
 \|F\|_{C^k}\leqslant C_k,\qquad |\eta-\Sigma(v)|\leqslant Cd.
\]
Thus for small $c_0$,
\[
 |\partial_t^{n+1}(F+\omega\cdot H)(t)|=|\partial_s^{n+1}\Phi(v+dt,\eta)|\geqslant C^{-1},
\]
while at $t_*=(v_*-v)/d$,
\[
 \partial_t^n(F+\omega\cdot H)(t_*)=0,\qquad
 \partial_t^h(F+\omega\cdot H)(t_*)=d^{h-n-1}z_h\quad(1\leqslant h<n).
\]
Differentiating the first identity with respect to $\omega$ gives
\[
 \nabla_\omega t_*=-\frac{H^{(n)}(t_*)}{\partial_t^{n+1}(F+\omega\cdot H)(t_*)},\qquad
 |\partial_\omega^\nu t_*|+\big|\partial_\omega^\nu(d^{h-n-1}z_h)\big|\leqslant C_\nu.
\]
Since $\eta=\Sigma(v)+d^{n+1}A^{-t}\omega$ with $\|d^{n+1}A^{-t}\|\leqslant Cd$, all $\omega$-derivatives of the cap cutoffs are uniformly bounded.

Put $w_h=d^{h-n-1}z_h$ $(1\leqslant h<n)$. Enlarge the cutoffs in $t_*,w_h$ and the chart so that they equal one on $\supp\psi$, $[-2,2]$ and the original chart support, respectively. For $\ell\geqslant1$ multiply by
\[
 1-\prod_{h=1}^{n-1}\chi(2^{n+1}w_h)=
 \begin{cases}
 1,&\max_h |w_h|\geqslant 2^{-n},\\
 0,&\max_h |w_h|\leqslant 2^{-n-1}.
 \end{cases}
\]
The resulting multiplier satisfies $S_{jdv}\Pi_{jdv}=S_{jdv}$. For small $c_0$ the same derivative bounds for $t_*,w_h$ give uniform $\omega$-derivative bounds for the enlarged symbol. Since $\Sigma_1\ne0$, on its support
\[
 C^{-1}2^{j(\beta+1)}\leqslant |\xi_1|\leqslant C2^{j(\beta+1)},\qquad
 C^{-1}d\leqslant \max_{1\leqslant h<n}|z_h|^{1/(n+1-h)}\leqslant Cd\quad(\ell\geqslant 1),\qquad
 |v_*-v|\leqslant Cd,
\]
so for fixed $\xi$ there are successively $O(1)$ choices of $j$, of $d$ (including $\ell=0$), and of $v\in d\Z$. Thus the enlarged caps have bounded overlap.

Let
\[
 y=E_j^{-1}x,\qquad \zeta=2\pi E_j\xi,\qquad \omega=-\Lambda^{-1}A^t(\zeta+\la\Sigma(v)).
\]
For $a\in C_c^\infty(\{|\omega|<C\})$, let $K_a$ be the kernel of $e^{-i\zeta\cdot y_0}a(\omega)$. Changing $\zeta$ to $\omega$ in Fourier inversion and integrating by parts, we get
\begin{equation}\label{eq:omega-kernel}
 |K_a(y)|\leqslant C_N|\det(A/\Lambda)|^{-1}\big(1+|\Lambda A^{-1}(y-y_0)|\big)^{-N}
 \max_{|\nu|\leqslant N}\|\partial_\omega^\nu a\|_\infty.
\end{equation}
For $N>n$ the substitution $z=\Lambda A^{-1}(y-y_0)$ gives
\[
 \|K_a\|_1\leqslant C_N\max_{|\nu|\leqslant N}\|\partial_\omega^\nu a\|_\infty,\qquad
 \big\||\det E_j|^{-1}K_a(E_j^{-1}\cdot)\big\|_1=\|K_a\|_1.
\]
For the cutoff of the original cap and that of $\Pi_{jdv}$, the derivative estimates just proved give a uniform $L^1$ bound for the corresponding kernels. We shall also use $\|A/\Lambda\|\leqslant Cd/\Lambda=C/m$.

Differentiating $\partial_s^h\Phi(v,\Sigma(v))=0$ successively gives
\[
 \Sigma'\cdot\Gamma^{(h)}=0\quad(1\leqslant h<n),\qquad
 \Sigma^{(a+1)}\cdot\Gamma^{(h)}
 =-\Sigma^{(a)}\cdot\Gamma^{(h+1)}=0\quad(a,h\geqslant1,\ a+h<n).
\]
Hence
\begin{equation}\label{eq:skew-orth}
 \Sigma^{(a)}(v)\cdot\Gamma^{(h)}(v)=0\quad(a,h\geqslant 1,\ a+h\leqslant n),\qquad
 \big|\Sigma^{(a)}(v)\cdot\Gamma^{(n+1-a)}(v)\big|\geqslant C^{-1}\quad(1\leqslant a\leqslant n),
\end{equation}
where the second bound follows from \eqref{eq:vandermonde}. Indeed,
\[
\begin{aligned}
 \prod_{a=1}^n|\Sigma^{(a)}(v)\cdot\Gamma^{(n+1-a)}(v)|
 &=\big|\det\big(\Sigma^{(a)}(v)\cdot\Gamma^{(h)}(v)\big)_{a,h=1}^n\big|\\
 &=|\det[\Sigma',\ldots,\Sigma^{(n)}]|\,|\det[\Gamma',\ldots,\Gamma^{(n)}]|\geqslant C^{-1},
\end{aligned}
\]
since every factor on the left-hand side is bounded above on $I$. Expanding $\eta-\Sigma(v)=\sum_{a=1}^n u_a\Sigma^{(a)}(v)$ and taking inner products successively with $\Gamma^{(h)}(v)$ ($h=1,\ldots,n$), we deduce from \eqref{cap} and \eqref{eq:skew-orth} that
\[
 |u_{n+1-h}|\leqslant C\Big(d^{n+1-h}+\sum_{a>n+1-h}|u_a|\Big)\leqslant Cd^{n+1-h},
\]
so every $\eta$ in the cap satisfies
\begin{equation}\label{frenet}
 \eta\in\Sigma(v)+\sum_{h=1}^n[-Cd^h,Cd^h]\Sigma^{(h)}(v).
\end{equation}

\begin{lem}\label{one}
There exist constants independent of $j,d$ and $v$ such that
\begin{equation}\label{onecap}
 \|S_{jdv}\|_{L^2\to L^2}\leqslant Cd\Lambda^{-1/n},\qquad
 \|S_{jdv}\|_{L^p\to L^p}\leqslant C_p d\Lambda^{-1/p}\quad\big(p>2(n-1)\big).
\end{equation}
Moreover, if $K_{jdv}$ denotes the kernel of $S_{jdv}$ in the coordinates $y=E_j^{-1}x$, then for all $L,N\geqslant 1$,
\[
 \|K_{jdv}\|_1\leqslant Cd,\qquad
 \int_{\operatorname{dist}(y,\Gamma(\{|s-v|\leqslant Cd\}))>L/m}|K_{jdv}(y)|\,dy\leqslant C_N dL^{-N}.
\]
\end{lem}

\begin{proof}
Choose $\chi_0\in C_c^\infty((-2,2))$ equal to one on $[-1,1]$, and decompose $S_{jdv}=S_{jdv}^{(1)}+S_{jdv}^{(2)}$ by inserting $\chi_0((s-v)/(C_1 d))$ and $1-\chi_0((s-v)/(C_1 d))$ into the $s$-integral.

Consider first $S_{jdv}^{(1)}$. Write the frequency cutoff of the cap as $\vartheta(\omega)$. Since $\zeta=2\pi E_j\xi$, its convolution kernel in the $y$ variables is
\[
 K_0(y)=(2\pi)^{-n}\int_{\R^n}e^{iy\cdot\zeta}
 \vartheta\big(-\Lambda^{-1}A^t(\zeta+\la\Sigma(v))\big)\,d\zeta.
\]
By \eqref{eq:omega-kernel} with $y_0=0$ and $N+n+1$ in place of $N$, and since $\|A/\Lambda\|\leqslant C/m$, we have
\[
 \|K_0\|_1\leqslant C,\qquad
 \int_{|y|>L/m}|K_0(y)|\,dy\leqslant C_N L^{-N}.
\]
Convolution with the arc measure on $|s-v|\leqslant 2C_1d$, of mass at most $Cd$ in absolute value, gives both kernel bounds for $S_{jdv}^{(1)}$ and, by Young's inequality, \eqref{onecap} for $\Lambda=1$. For $\ell\geqslant1$ use the mean value theorem at $t_*$ in the first case below and integrate the sign-definite $(n+1)$st derivative in the second. We get
\[
 \sum_{h=1}^n|\partial_t^h(F+\omega\cdot H)(t)|
 \geqslant
 \begin{cases}
  2^{-n}-C\delta,&|t-t_*|\leqslant\delta,\\
  C^{-1}|t-t_*|,&|t-t_*|>\delta.
 \end{cases}
\]
Taking $\delta>0$ small, we have
\[
 \sum_{h=1}^n|\partial_t^h(F+\omega\cdot H)(t)|\geqslant C^{-1}\qquad(|t|\leqslant 2C_1+1),
\]
and hence, by Section~\ref{sec:interior},
\[
 \|S_{jdv}^{(1)}\|_{L^2\to L^2}\leqslant Cd\Lambda^{-1/n}.
\]
Factor out $e^{i\la v^{-\beta}-i\zeta\cdot\Gamma(v)}$ and put
\[
 \zeta'=A^t(\zeta+\la\Sigma(v))=-\Lambda\omega,\qquad
 \Lambda(F+\omega\cdot H)=\Lambda F-\zeta'\cdot H.
\]
These changes preserve multiplier norms. The multiplier for $d^{-1}S_{jdv}^{(1)}$ is now the slice $\zeta_{n+1}=-\Lambda$ of
\[
 \int_{\R}e^{-i(\zeta'\cdot H(t)+\zeta_{n+1}F(t))}\chi_0(t/C_1)b(v+dt)\,
   \vartheta(-\zeta'/\Lambda)\chi_1\Big(\frac{\zeta_{n+1}+\Lambda}{c\Lambda}\Big)\,dt.
\]
We apply Lemma~\ref{lem:slice} with $L=n$ to $\gamma=(H,F)/(2\pi)$. Since $\|H-\mu\|_{C^n}\leqslant Cd$ and $|\zeta_{n+1}+\Lambda|\leqslant 2c\Lambda$ on the support of the amplitude, taking $c>0$ sufficiently small ensures that $C^{-1}\Lambda\leqslant |(\zeta',\zeta_{n+1})|\leqslant C\Lambda$ and
\begin{align*}
 |\gamma'(t)\wedge\cdots\wedge\gamma^{(n)}(t)|
 &\geqslant (2\pi)^{-n}|\det[H'(t),\ldots,H^{(n)}(t)]|\geqslant C^{-1},\\
 2\pi\sum_{h=1}^n|\gamma^{(h)}(t)\cdot(\zeta',\zeta_{n+1})|
 &\geqslant \Lambda\sum_{h=1}^n|\partial_t^h(F+\omega\cdot H)(t)|-Cc\Lambda\geqslant C^{-1}\Lambda.
\end{align*}
Each frequency derivative of the amplitude produces a factor $C\Lambda^{-1}$ (also after one $t$-derivative), so Lemma~\ref{lem:slice} yields $\|S_{jdv}^{(1)}\|_{L^p\to L^p}\leqslant C_p d\Lambda^{-1/p}$ for $p>2(n-1)$.

It remains to estimate $S_{jdv}^{(2)}$. Observe that any linear combination of $n+1$ distinct powers of $s>0$ with nonzero coefficients has at most $n$ positive zeros counting multiplicities, as follows by induction on $n$ via dividing by the lowest power, differentiating and applying Rolle's theorem.
For $v\in I_0$ the function $\partial_s\Phi(s,\Sigma(v))$ has a zero of order $n$ at $s=v$. By Taylor's formula, for $(s,v)\in I\times I_0$ we have
\[
 \partial_s\Phi(s,\Sigma(v))=(s-v)^n Q(s,v),\qquad
 Q(s,v)=\frac1{(n-1)!}\int_0^1(1-t)^{n-1}
 \partial_s^{n+1}\Phi(v+t(s-v),\Sigma(v))\,dt.
\]
The zero count shows that $Q(s,v)\ne 0$ for $s\ne v$, and $Q(v,v)=\partial_s^{n+1}\Phi(v,\Sigma(v))/n!\ne 0$. Since $Q$ is smooth on the compact set $I\times I_0$, we obtain
\[
 C^{-1}|s-v|^n\leqslant |\partial_s\Phi(s,\Sigma(v))|\leqslant C|s-v|^n\qquad ((s,v)\in I\times I_0).
\]
Differentiating the identity for $\partial_s\Phi$ also gives $|\partial_s^h\Phi(s,\Sigma(v))|\leqslant C|s-v|^{n+1-h}$ for $1\leqslant h\leqslant n$. Decompose $|s-v|\geqslant C_1d$ smoothly into dyadic shells $Rd/2\leqslant |s-v|\leqslant 2Rd$, where $R\geqslant C_1$ and $Rd\leqslant C$. Put $u=(s-v)/(Rd)$. All derivatives of the shell cutoffs in $u$ are uniformly bounded. Expanding $\Gamma^{(h)}(s)$ about $v$ and using \eqref{cap}, we have
\[
 \big|(\eta-\Sigma(v))\cdot\Gamma^{(h)}(s)\big|
 \leqslant C\sum_{a=h}^n d^{n+1-a}|s-v|^{a-h}+Cd|s-v|^{n+1-h}
 \leqslant CR^{-1}(Rd)^{n+1-h}\qquad(1\leqslant h\leqslant n).
\]
Removing the translation by $\Gamma(v)$, put $\widetilde{\Phi}(u,\omega)=\la[\Phi(v+Rdu,\eta)-(\eta-\Sigma(v))\cdot\Gamma(v)]$. Choosing $C_1$ sufficiently large makes the $h=1$ perturbation at most half of $|\partial_s\Phi(s,\Sigma(v))|$, while $Rd\leqslant C$ controls derivatives of order $a>n$, yielding
\[
 |\partial_u\widetilde{\Phi}|\geqslant C^{-1}\Lambda R^{n+1},\qquad
 |\partial_u^a\widetilde{\Phi}|\leqslant C_a\Lambda R^{n+1}\quad(a\geqslant 1).
\]
To estimate the derivatives in $\omega$, we use the definition of $A$ and expand $\Gamma$ at $v$. This gives
\[
 \Lambda^{-1}\nabla_\omega\widetilde{\Phi}
 = A^{-1}\big(\Gamma(v+Rdu)-\Gamma(v)\big)
 =\mu(Ru)+\mathcal R(u).
\]
The $h$th component of $\mu(Ru)$ is $(Ru)^h/h!$. Since $\|A^{-1}\|\leqslant Cd^{-n}$ and $Rd\leqslant C$, Taylor's formula for $a\leqslant n$ and direct differentiation for $a>n$ yield
\[
 |\partial_u^a\mathcal R(u)|
 \leqslant C_a d^{-n}
 \begin{cases}
 (Rd)^{n+1},&0\leqslant a\leqslant n,\\
 (Rd)^a,&a>n
 \end{cases}
 \leqslant C_a R^n.
\]
Thus
\[
 |\partial_u^a\nabla_\omega\widetilde{\Phi}|\leqslant C_a\Lambda R^n,\qquad
 \big|\partial_u^a(1/\partial_u\widetilde{\Phi})\big|\leqslant C_a(\Lambda R^{n+1})^{-1}
 \quad(a\geqslant0).
\]
Write $a_2$ for the translated symbol of $S_{jdv}^{(2)}$. Since $\widetilde{\Phi}$ is affine in $\omega$, $|\nu|=k$ derivatives give at most $k$ phase factors $\nabla_\omega\widetilde{\Phi}$. Integrating by parts $M$ times in $u$ on each shell yields
\[
 \|\partial_\omega^\nu a_2\|_\infty
 \leqslant C_{k,M}d\sum_R R(\Lambda R^{n+1})^{-M}(1+\Lambda R^n)^k
 \leqslant C_{k,B}d\Lambda^{-B}
 \qquad(M\geqslant k+B+2).
\]
Indeed, $\Lambda\geqslant1$ and the dyadic sum of $R^{1-(n+1)M+nk}$ converges. Restoring the translation $y_0=\Gamma(v)$ and applying \eqref{eq:omega-kernel}, we obtain
\[
 |K_{jdv}^{(2)}(y)|\leqslant C_{N,B}d\Lambda^{-B}|\det(A/\Lambda)|^{-1}
 \big(1+|\Lambda A^{-1}(y-\Gamma(v))|\big)^{-N}.
\]
Replacing $N$ by $N+n+1$ and integrating gives
\[
 \|K_{jdv}^{(2)}\|_1\leqslant C_B d\Lambda^{-B},\qquad
 \int_{|y-\Gamma(v)|>L/m}|K_{jdv}^{(2)}(y)|\,dy\leqslant C_N dL^{-N}.
\]
Young's inequality with $B\geqslant1$ proves \eqref{onecap} for $S_{jdv}^{(2)}$.
\end{proof}

\section{Estimates at a fixed scale}\label{products}

Fix a chart as in Section~\ref{geom} and put $q=2n$. In Sections~\ref{products}--\ref{trans} all sums are finite, with omitted terms set equal to zero and bounds uniform in the choice of scales and caps. Write
\[
 g_{jdv}=\la_j^{1/q}S_{jdv}f,\qquad
 G_{jd}=\sum_v g_{jdv},\qquad
 F_j=\sum_d G_{jd}=\sum_{d,v}g_{jdv}.
\]
Let $|f|\leqslant\chi_E$, $|E|<\infty$. Put $e_{jdv}=\|\Pi_{jdv}f\|_2^2$. By \eqref{eq:omega-kernel},
\[
 \|\Pi_{jdv}f\|_\infty\leqslant C\|f\|_\infty\leqslant C.
\]
Plancherel's theorem and bounded overlap give, for $2\leqslant p<\infty$,
\begin{equation}\label{energy}
 \sum_{j,d,v}e_{jdv}\leqslant C\|f\|_2^2\leqslant C|E|,\qquad
 \|\Pi_{jdv}f\|_p^p\leqslant \|\Pi_{jdv}f\|_\infty^{p-2}e_{jdv}\leqslant C_p e_{jdv}.
\end{equation}
Since
\[
 S_{jdv}=S_{jdv}\Pi_{jdv},\qquad
 \la_j^{1/q}d\Lambda^{-1/p}=d^{1/2-1/p}m^{1/q-1/p},
\]
it follows from \eqref{onecap} and \eqref{energy} that
\begin{equation}\label{estimate}
 \|g_{jdv}\|_p\leqslant C_p d^{1/2-1/p}m^{1/q-1/p}e_{jdv}^{1/p}
 \qquad\big(2(n-1)<p<\infty,\ |f|\leqslant \chi_E\big).
\end{equation}

Fix $j$, and let $J=[a-B/2,a+B/2]$ be an interval in the coordinate chart. Assume first that $0<B\leqslant B_*$ for a small positive constant $B_*$ so that $[a-B,a+B]$ stays in a fixed compact subinterval of $(0,\infty)$, and define
\[
 U_B=\big[\Sigma'(a),\ldots,\Sigma^{(n)}(a)\big]\diag(B^h)_{h=1}^n,\qquad
 \sigma_B(t)=U_B^{-1}\big(\Sigma(a+Bt)-\Sigma(a)\big)\quad(t\in[-1,1]).
\]
Expanding $\Sigma(a+Bt)$ about $a$ up to order $n$ and differentiating up to order $2n+1$ gives
\begin{align*}
 \big\|\partial_t^l\big(\Sigma(a+Bt)-\Sigma(a)-U_B\mu(t)\big)\big\|_\infty
 &\leqslant C
 \begin{cases}
   B^{n+1},& 0\leqslant l\leqslant n,\\
   B^l,& n<l\leqslant 2n+1,
 \end{cases}\\
 \|\sigma_B-\mu\|_{C^{2n+1}([-1,1])}&\leqslant C\|U_B^{-1}\|B^{n+1}\leqslant CB,
\end{align*}
where $\mu(t)=(t,t^2/2!,\ldots,t^n/n!)$. Because $U_B^{-1}\Sigma^{(h)}(v)=B^{-h}\sigma_B^{(h)}(t_v)$ for $v=a+Bt_v\in J$, \eqref{frenet} implies that
\[
 U_B^{-1}(\eta-\Sigma(a))\in\sigma_B(t_v)+\sum_{h=1}^n[-C(d/B)^h,C(d/B)^h]\sigma_B^{(h)}(t_v).
\]
We claim that for every interval $J$ in the chart of length $B\geqslant d$, every $2\leqslant p\leqslant n(n+1)$ and every $\eps>0$,
\begin{equation}\label{dec}
 \Big\|\sum_{v\in J}g_{jdv}\Big\|_p
 \leqslant C_{\eps,p}(B/d)^\eps\Big(\sum_{v\in J}\|g_{jdv}\|_p^2\Big)^{1/2}.
\end{equation}
For $I\subseteq J$ write $G(I)=\sum_{v\in I}g_{jdv}$. Let $M$ be a large integer with $M^{-n}\leqslant B_*$. Divide $I$ into $M$ equal intervals $I_\nu$, assigning each endpoint once. Suppose
\[
 Md\leqslant H=|I|\leqslant M^{-n},\qquad
 s_\nu=-\frac12+\frac{\nu-1/2}{M}\quad(1\leqslant\nu\leqslant M).
\]
In the coordinates of $I$ with midpoint $a$, for $v\in I_\nu$ we have
\[
 t_v=\frac{v-a}{H},\qquad |t_v-s_\nu|\leqslant\frac1{2M},\qquad
 \frac dH\leqslant\frac1M,\qquad
 \|\sigma_H-\mu\|_{C^n}\leqslant CH\leqslant CM^{-n}.
\]
Since $\det[\mu',\ldots,\mu^{(n)}]=1$, Taylor's formula at $s_\nu$ and \eqref{frenet} give, on the cap centered at $v$,
\begin{align*}
 U_H^{-1}(\eta-\Sigma(a))&=\mu(s_\nu)+\sum_{h=1}^n u_h\mu^{(h)}(s_\nu),\\
 |u_h|&\leqslant C\Big(M^{-n}+\sum_{l=0}^h(d/H)^l|t_v-s_\nu|^{h-l}\Big)
 \leqslant C_0M^{-h}.
\end{align*}
Fix an integer $A>\max\{1,C_0\}$ and put $\delta=A/M$. Then
\[
 |u_h|\leqslant\delta^h,\qquad
 \nu\equiv\nu'\pmod A,\quad \nu\ne\nu'
 \quad\Longrightarrow\quad |s_\nu-s_{\nu'}|\geqslant\delta.
\]
Complete each class to a maximal $\delta$-separated set in $[-1,1]$, assigning zero to the added points. Apply \cite[Theorem~2.12, (2.37)]{KLO} to $\mu$ in each class and sum. The common affine change of frequency cancels from both sides. Thus
\[
 \|G(I)\|_p\leqslant C_{\eps,p}M^{\eps/2}
 \Big(\sum_{\nu=1}^M\|G(I_\nu)\|_p^2\Big)^{1/2}.
\]
Here $C_{\eps,p}$ is independent of $M$. Choose $M$ so that $C_{\eps,p}\leqslant M^{\eps/2}$. Let $\mathcal P_k$ divide $J$ into $NM^k$ equal intervals, where
\[
 N=\lceil BM^n\rceil,\qquad B_k=\frac{B}{NM^k},\qquad
 L=\min\{k\geqslant0:B_k<Md\},\qquad
 S_k^2=\sum_{I\in\mathcal P_k}\|G(I)\|_p^2.
\]
Since $B_0\leqslant M^{-n}$ and each $I\in\mathcal P_L$ contains at most $M$ centers,
\[
 S_k\leqslant M^\eps S_{k+1}\quad(0\leqslant k<L),\qquad
 S_L^2\leqslant M\sum_{v\in J}\|g_{jdv}\|_p^2.
\]
If $L>0$, $B_{L-1}\geqslant Md$ gives $M^L\leqslant B/d$. This also holds for $L=0$ since $B\geqslant d$. Hence
\[
 \|G(J)\|_p\leqslant N^{1/2}S_0
 \leqslant N^{1/2}M^{\eps L}S_L
 \leqslant (NM)^{1/2}(B/d)^\eps
 \Big(\sum_{v\in J}\|g_{jdv}\|_p^2\Big)^{1/2}.
\]
The chart is bounded, so $N\leqslant 1+CM^n$. This proves \eqref{dec}.

We shall need the following overlap lemma.

\begin{lem}\label{lem:overlap}
In the larger chart let $I_i\subset I_0$ $(1\leqslant i\leqslant n)$ satisfy
\[
 |I_0|=H\leqslant H_0,\qquad \operatorname{dist}(I_i,I_l)\geqslant H/K\quad(i\ne l).
\]
Intersect each $I_i$ with a half-open grid of mesh $B\leqslant H$. Denote the nonempty pieces by $\mathcal J_i$. For $J\in\mathcal J_i$ let $\Omega_J$ be the union of the $\eta$-supports of the caps with $v\in J$, $d\leqslant B$. Then for $\epsilon_i=\pm1$,
\[
 \sup_{\eta\in\R^n}\#\Big\{(J_1,\ldots,J_n)\in\mathcal{J}_1\times\cdots\times\mathcal{J}_n:
 \eta\in\sum_{i=1}^n\epsilon_i\Omega_{J_i}\Big\}\leqslant C_K,
\]
provided $H_0=H_0(K)>0$ is chosen sufficiently small.
\end{lem}

\begin{proof}
Let $a$ be the midpoint of $I_0$ and put
\[
 \Psi(t)=\sum_{i=1}^n\epsilon_i\sigma_H(t_i),\qquad
 \mathcal{T}_K=\big\{t\in[-1/2,1/2]^n:|t_i-t_l|\geqslant 1/K\ (i\ne l)\big\}.
\]
For any $t_i\in H^{-1}(J_i-a)$, since $|J_i|\leqslant B$, \eqref{frenet} implies that whenever $\eta\in\sum_{i=1}^n\epsilon_i\Omega_{J_i}$,
\[
 \left|U_H^{-1}\Big(\eta-\sum_{i=1}^n\epsilon_i\Sigma(a)\Big)-\Psi(t)\right|\leqslant C\frac{B}{H}.
\]
On the other hand, $\|\sigma_H-\mu\|_{C^2}\leqslant CH$ and the Vandermonde determinant formula show that for $t\in\mathcal{T}_K$ and $H_0=H_0(K)$ sufficiently small,
\[
 |\det D\Psi(t)|\geqslant \frac{\prod_{1\leqslant i<l\leqslant n}|t_i-t_l|}{\prod_{h=0}^{n-1}h!}-CH
 \geqslant \tfrac12 c_n K^{-n(n-1)/2}.
\]
Since $\|D\Psi\|\leqslant C$, we have $\inf_{|u|=1}|D\Psi(t)u|\geqslant\kappa_K>0$. Put
\[
 M_K=1+\sup_{0<H\leqslant H_0}\|D^2\Psi\|_{L^\infty([-1,1]^n)},\qquad
 r_K=\min\Big\{\frac14,\frac{\kappa_K}{2M_K}\Big\}.
\]
Cover $\mathcal T_K$ by at most $C_K$ balls $\mathcal B(c,r_K)$ with $c\in\mathcal T_K$. For $t,t'$ in one ball the mean value estimate gives
\[
 |\Psi(t)-\Psi(t')|\geqslant |D\Psi(c)(t-t')|-M_K r_K|t-t'|\geqslant \frac{\kappa_K}{2}|t-t'|.
\]
For fixed $\eta$, any two admissible points in the same ball thus satisfy
\[
 |t-t'|\leqslant 2\kappa_K^{-1}|\Psi(t)-\Psi(t')|\leqslant C_K B/H.
\]
Each coordinate meets at most $C_K$ grid intervals of length $B/H$. Summing over the balls proves the lemma.
\end{proof}

We can now prove the $L^q$ estimates at a fixed scale $j$.

\begin{prop}\label{single}
For each fixed $j$,
\[
 \|F_j\|_q^q\leqslant C\sum_{d,v}e_{jdv}\qquad(|f|\leqslant \chi_E),
\]
and for each fixed $j,d$ and any $f\in\mathscr{S}(\R^n)$,
\begin{equation}\label{same}
 \|G_{jd}\|_q^q\leqslant C\sum_v\|\Pi_{jdv}f\|_q^q.
\end{equation}
\end{prop}

\begin{proof}
Omitting the fixed index $j$ from the notation, assume first that $|f|\leqslant \chi_E$. We prove by induction that for every subinterval $I_0$ of length $H\leqslant H_0$ in the larger coordinate chart,
\begin{equation}\label{ind}
 \Big\|\sum_{d\leqslant H,\,v\in I_0}g_{dv}\Big\|_q^q
 \leqslant C_* H^{n-1}\sum_{d\leqslant H,\,v\in I_0}e_{dv}
\end{equation}
Here $C_*$ is independent of $H$. At $H=H_0$ the sum includes every cap. We use induction on
\[
 N(H)=\max\{0,1+\lfloor\log_K(H\la^{1/(n+1)})\rfloor\}.
\]
For $N(H)=0$ the sum is empty. Otherwise $N(H/K)=N(H)-1$.

Divide $I_0$ into $K$ equal intervals $I_m$, assigning division points to the right. Put
\[
 \mathcal A=\{(d,v):H/K<d\leqslant H,\ v\in I_0\},\qquad
 \#\mathcal A\leqslant CK(1+\lceil\log_2K\rceil).
\]
Indeed each width has at most $1+H/d$ centers. By \eqref{estimate},
\[
 \Big\|\sum_{(d,v)\in\mathcal{A}}g_{dv}\Big\|_q^q
 \leqslant (\#\mathcal{A})^{q-1}\sum_{(d,v)\in\mathcal{A}}\|g_{dv}\|_q^q
 \leqslant C_K\sum_{(d,v)\in\mathcal{A}}d^{n-1}e_{dv}
 \leqslant C_K H^{n-1}\sum_{(d,v)\in\mathcal{A}}e_{dv}.
\]
To treat the remaining widths $d\leqslant H/K$, set $U_m=\sum_{d\leqslant H/K,\,v\in I_m}g_{dv}$ ($1\leqslant m\leqslant K$). We claim the pointwise inequality
\[
 \Big|\sum_{m=1}^K U_m\Big|^q
 \leqslant C_n\sum_{m=1}^K|U_m|^q
 +(2K)^q\sum_{\substack{1\leqslant m_1,\ldots,m_n\leqslant K\\ |m_i-m_l|\geqslant 2\ (i\ne l)}}
  \prod_{\nu=1}^n|U_{m_\nu}|^2,\qquad
 C_n=2^q[3(n-1)]^{q-1}.
\]
To see this, put
\[
 S=\Big|\sum_m U_m\Big|,\qquad
 \mathcal N_0=\{m:|U_m|\geqslant S/(2K)\},\qquad
 \sum_{m\in\mathcal N_0}|U_m|\geqslant S/2.
\]
Take a maximal $2$-separated subset $\mathcal N_*$ of $\mathcal N_0$. Then $\#\mathcal N_0\leqslant3\#\mathcal N_*$. If $\#\mathcal N_*<n$, H\"older's inequality gives
\[
 S^q\leqslant 2^q(\#\mathcal N_0)^{q-1}\sum_{m\in\mathcal N_0}|U_m|^q
 \leqslant C_n\sum_m|U_m|^q.
\]
Otherwise choose $m_1<\cdots<m_n$ in $\mathcal N_*$. Since $q=2n$,
\[
 S^q=\prod_{\nu=1}^n S^2\leqslant (2K)^q\prod_{\nu=1}^n |U_{m_\nu}|^2.
\]

Relabel any $n$ pairwise nonadjacent intervals as $I_1,\ldots,I_n$. Then
\[
 \operatorname{dist}(I_i,I_l)\geqslant H/K\quad(i\ne l),\qquad
 U_i=\sum_{d\leqslant H/K}U_{i,d},\qquad U_{i,d}=\sum_{v\in I_i}g_{dv}.
\]
It follows that
\[
 \int_{\R^n}\prod_{i=1}^n|U_i|^2\,dx
 =\sum_{d_1^\pm,\ldots,d_n^\pm\leqslant H/K}\int_{\R^n}\prod_{i=1}^n U_{i,d_i^+}\overline{U_{i,d_i^-}}\,dx.
\]
For each term put
\[
 d_{\max}=\max_{i,\pm}d_i^\pm,\qquad d_{\min}=\min_{i,\pm}d_i^\pm,\qquad
 \cD=d_{\max}/d_{\min}.
\]
Write the integrand as $V_1V_2$, taking one factor from each $I_i$ in each product. Put both extreme widths in $V_1$ if they come from different intervals. Otherwise take a width $d_*$ from another interval and use
\[
 \max\{d_{\max}/d_*,d_*/d_{\min}\}\geqslant\cD^{1/2}
\]
to select the corresponding extreme for $V_1$ together with $d_*$. Thus, writing $d_i$ for the widths in $V_1$,
\[
 \frac{\max_i d_i}{\min_i d_i}\geqslant\cD^{1/2},\qquad
 \Big|\int_{\R^n}V_1V_2\,dx\Big|\leqslant\|V_1\|_2\|V_2\|_2.
\]

For either product write
\[
 V=\prod_{i=1}^n u_i,\qquad B=\max_i d_i,\qquad b_0=\min_i d_i,\qquad
 u_i=\sum_{J_i\in\mathcal J_i}u_{i,J_i},
\]
where $d_i$ is the width of $u_i$ and $\mathcal J_i$ is the grid of mesh $B$ in Lemma~\ref{lem:overlap}. We have
\[
 -\frac{2\pi E_j}{\la_j}\supp\Big(\prod_{i=1}^n u_{i,J_i}\Big)^{\wedge}
 \subset\sum_{i=1}^n\epsilon_i\Omega_{J_i},
\]
where $\epsilon_i=-1$ for a conjugate and $1$ otherwise. Compact Fourier support gives $u_{i,J_i}\in L^2\cap L^\infty$. By Lemma~\ref{lem:overlap}, Plancherel and Cauchy--Schwarz in frequency, followed by H\"older with $\sum_i 1/a_i=1/2$,
\[
 \Big\|\prod_{i=1}^n u_i\Big\|_2^2
 \leqslant C_K\sum_{J_1,\ldots,J_n}\Big\|\prod_{i=1}^n u_{i,J_i}\Big\|_2^2
 \leqslant C_K\prod_{i=1}^n\Big(\sum_{J_i\in\mathcal{J}_i}\|u_{i,J_i}\|_{a_i}^2\Big).
\]
Reorder so that $d_1=B$, $d_n=b_0$. Put $\cE_i=\sum_{v\in I_i}e_{d_i v}$ and choose $\sigma>0$ so small that
\[
 \frac1{a_1}=\frac1q+\sigma,\qquad a_i=q\ (1<i<n),\qquad
 \frac1{a_n}=\frac1q-\sigma,\qquad 2(n-1)<a_i<n(n+1).
\]
Apply \eqref{dec} on $J_i$ if $|J_i|\geqslant d_i$. Otherwise $J_i$ contains at most one center. By \eqref{estimate} and H\"older over at most $CH/d_i$ centers,
\begin{align*}
 \Big(\sum_{J_i\in\mathcal{J}_i}\|u_{i,J_i}\|_{a_i}^2\Big)^{1/2}
 &\leqslant C_\eps(B/d_i)^\eps\Big(\sum_{v\in I_i}\|g_{d_i v}\|_{a_i}^2\Big)^{1/2}\\
 &\leqslant C_\eps(B/d_i)^\eps(H/d_i)^{1/2-1/a_i}d_i^{1/2-1/a_i}(\la d_i^n)^{1/q-1/a_i}\cE_i^{1/a_i}\\
 &=C_\eps(B/d_i)^\eps H^{1/2-1/a_i}(\la d_i^n)^{1/q-1/a_i}\cE_i^{1/a_i}.
\end{align*}
Since
\[
 \sum_i\Big(\frac12-\frac1{a_i}\Big)=\frac{n-1}2,\qquad
 \prod_i(\la d_i^n)^{1/q-1/a_i}=(b_0/B)^{n\sigma},\qquad
 \prod_i(B/d_i)^\eps\leqslant(B/b_0)^{n\eps},
\]
multiplication gives
\[
 \Big\|\prod_{i=1}^n u_i\Big\|_2
 \leqslant C_{K,\eps}H^{(n-1)/2}\Big(\frac{b_0}{B}\Big)^{n(\sigma-\eps)}\prod_{i=1}^n\cE_i^{1/a_i}.
\]
Take $0<\eps<\sigma$ and $c=n(\sigma-\eps)/2$. By the choice of $V_1$,
\[
 (b_0/B)^{n(\sigma-\eps)}\leqslant
 \begin{cases}\cD^{-c}&\text{for } V_1,\\ 1&\text{for }V_2.\end{cases}
\]
The weights $1/a_i$ in the two products sum to $1/2+1/2=1$. The arithmetic--geometric mean inequality gives
\[
 \|V_1\|_2\|V_2\|_2\leqslant C_K H^{n-1}\cD^{-c}\sum_{i=1}^n\sum_{v\in I_i}\big(e_{d_i^+ v}+e_{d_i^- v}\big).
\]
Setting $h=\log_2\cD\geqslant 0$, once one width is fixed each of the remaining $2n-1$ widths can take at most $2h+1$ dyadic values, so summing over all width $2n$-tuples and all separated $n$-tuples of subintervals bounds the separated-product contribution by
\[
 C_K H^{n-1}\Big(\sum_{h\geqslant 0}(2h+1)^{2n-1}2^{-ch}\Big)\sum_{d\leqslant H,\,v\in I_0}e_{dv}
 \leqslant C_K' H^{n-1}\sum_{d\leqslant H,\,v\in I_0}e_{dv}.
\]
Meanwhile, applying the induction hypothesis to each $I_m$ gives
\[
 \sum_{m=1}^K\|U_m\|_q^q\leqslant C_*(H/K)^{n-1}\sum_{d\leqslant H/K,\,v\in I_0}e_{dv}.
\]
Combining the pieces via $|x+y|^q\leqslant 2^{q-1}(|x|^q+|y|^q)$, we obtain
\[
 \Big\|\sum_{d\leqslant H,\,v\in I_0}g_{dv}\Big\|_q^q
 \leqslant \big(2^{q-1}C_n K^{1-n}C_*+2^{q-1}C_K''\big)H^{n-1}\sum_{d\leqslant H,\,v\in I_0}e_{dv}.
\]
Choose $K$ first, then $H_0=H_0(K)$ as in Lemma~\ref{lem:overlap}, and finally $C_*$ so that
\[
 2^{q-1}C_nK^{1-n}\leqslant\tfrac12,\qquad C_*=2^q C_K'',\qquad
 2^{q-1}C_nK^{1-n}C_*+2^{q-1}C_K''\leqslant C_*.
\]
This proves \eqref{ind}.

For fixed $d$ and $f\in\mathscr S(\R^n)$ use the same induction with
\[
 e_{dv}=\|\Pi_{jdv}f\|_q^q,\qquad B=b_0=d,\qquad a_1=\cdots=a_n=q.
\]
For $H/K<d\leqslant H$, \eqref{onecap} gives
\[
 \|g_{dv}\|_q\leqslant C\la^{1/q}d\Lambda^{-1/q}\|\Pi_{jdv}f\|_q
 =Cd^{1/2-1/q}\|\Pi_{jdv}f\|_q.
\]
For $d\leqslant H/K$, each $J_i$ contains at most $C$ centers. The triangle and H\"older inequalities give
\[
 \Big(\sum_{J_i\in\mathcal{J}_i}\|u_{i,J_i}\|_q^2\Big)^{1/2}
 \leqslant C(H/d)^{1/2-1/q}d^{1/2-1/q}\Big(\sum_{v\in I_i}\|\Pi_{jdv}f\|_q^q\Big)^{1/q}
 =CH^{1/2-1/q}\Big(\sum_{v\in I_i}\|\Pi_{jdv}f\|_q^q\Big)^{1/q}.
\]
Multiplying over $1\leqslant i\leqslant n$, squaring, applying the arithmetic--geometric mean inequality and closing the induction on $\sum_{m=1}^K\|U_m\|_q^q$ as above proves \eqref{same}.
\end{proof}

\section{Boundary estimates for \texorpdfstring{$2\leqslant P<2n$}{2<=P<2n}}\label{cross}

To sum across scales $j$, we examine the frequency support of pairwise products $g_{jDv}\overline{g_{jdw}}$. Put $R_j(\xi)=|E_j\xi|$, and for a small constant $c_\ang>0$ to be determined in Lemma~\ref{sectors}, define the cones
\[
 \ang_j=\big\{\xi\in\R^n:\text{there exist }i\ne l\text{ with }|(E_j\xi)_i|,\,|(E_j\xi)_l|\geqslant c_\ang R_j(\xi)\big\}.
\]
Fix a real-valued radial cutoff $\psi_0\in C_c^\infty(\R^n)$ equal to one for $|\xi|\leqslant 1$ and vanishing for $|\xi|\geqslant 2$, and for $R>0$ define
\[
 (P_{j,R}h)^\wedge(\xi)=\psi_0(E_j\xi/R)\widehat{h}(\xi),\qquad
 B_{j,R}=P_{j,R}-P_{j,R/2}.
\]
By Fourier inversion, the convolution kernels of $P_{j,R}$ and $B_{j,R}$ are bounded in modulus by $CW_{j,R}$, where
\[
 W_{j,R}(x)=|\det E_j|^{-1}R^n\big(1+R|E_j^{-1}x|\big)^{-N}\qquad(N=2n+3).
\]
Since each ellipsoid $|E_j^{-1}x|\leqslant 2^a/R$ sits inside an axis-parallel rectangle of comparable measure, decomposing into dyadic annuli shows that the strong maximal operator $\mathcal{M}$ satisfies
\[
 \|W_{j,R}\|_1\leqslant C,\qquad
 W_{j,R}*|h|\leqslant C\sum_{a\geqslant 0}2^{-a(N-n)}\mathcal{M}h\leqslant C\mathcal{M}h,\qquad
 \|\mathcal{M}\|_{L^s\to L^s}\leqslant C_s\quad(1<s<\infty).
\]

\begin{lem}\label{sectors}
Let $v$ and $w$ be the centers of two caps of widths $D$ and $d$ at the same scale $j$, with $d\leqslant D$. Then
\[
 \supp(g_{jDv}\overline{g_{jdw}})^{\wedge}\subset\ang_j\cup\big\{\xi\in\R^n:R_j(\xi)\leqslant C\la_j D^n\big\}.
\]
Moreover, for this constant $C$, there exists $C'>0$ such that whenever $|v-w|>C'D$,
\[
 \supp(g_{jDv}\overline{g_{jdw}})^{\wedge}\cap\big\{\xi\in\R^n:R_j(\xi)\leqslant 2C\la_j D^n\big\}=\varnothing.
\]
\end{lem}

\begin{proof}
For $\xi\in\supp(g_{jDv}\overline{g_{jdw}})^\wedge$ we have
\[
 -2\pi E_j\xi/\la_j=\eta-\eta',
 \qquad \eta\in\operatorname{cap}(D,v),\quad\eta'\in\operatorname{cap}(d,w).
\]
If $|v-w|>C_2D$ with $C_2$ large, \eqref{frenet} and $C^{-1}\leqslant|\Sigma_i'|\leqslant C$ give
\[
 C^{-1}|v-w|\leqslant |(\eta-\eta')_i|\leqslant |\Sigma_i(v)-\Sigma_i(w)|+CD\leqslant C|v-w|
 \qquad(1\leqslant i\leqslant n).
\]
Thus $\xi\in\ang_j$ for small $c_\ang$. Since $D^n\leqslant D$, for $C'>\max\{C_2,2C/c_1\}$,
\[
 |v-w|>C'D\quad\Longrightarrow\quad
 R_j(\xi)\geqslant c_1\la_j|v-w|>2C\la_jD^n.
\]

Suppose next that $|v-w|\leqslant C_2 D$. By Taylor's formula, \eqref{cap} and \eqref{eq:skew-orth} (allowing $C_3$ to depend on $C_2$), we have $|(\eta-\Sigma(v))\cdot\Gamma'(v)|\leqslant C_1 D^n$,
\[
 |(\Sigma(w)-\Sigma(v))\cdot\Gamma'(v)|
 \leqslant \sum_{a=1}^{n-1}\frac{|v-w|^a}{a!}|\Sigma^{(a)}(v)\cdot\Gamma'(v)|+C|v-w|^n
 \leqslant C_3 D^n,
\]
and
\[
 \big|(\eta'-\Sigma(w))\cdot\Gamma'(v)\big|
 \leqslant \sum_{a=0}^{n-1}\frac{|v-w|^a}{a!}\big|(\eta'-\Sigma(w))\cdot\Gamma^{(a+1)}(w)\big|+Cd|v-w|^n
 \leqslant C_1\sum_{a=0}^n d^{n-a}|v-w|^a\leqslant C_3 D^n.
\]
Hence $|(\eta-\eta')\cdot\Gamma'(v)|\leqslant (C_1+2C_3)D^n$. For $\xi\notin\ang_j$ choose a maximal coordinate $i$. Then
\[
 |(E_j\xi)_i|\geqslant R_j(\xi)/\sqrt n,\qquad
 |(E_j\xi)_l|<c_\ang R_j(\xi)\quad(l\ne i).
\]
Since $C^{-1}\leqslant|\Gamma_l'(v)|\leqslant C$, taking $c_\ang$ small gives
\[
 R_j(\xi)\leqslant C_1|E_j\xi\cdot\Gamma'(v)|
 =\frac{C_1\la_j}{2\pi}|(\eta-\eta')\cdot\Gamma'(v)|\leqslant C_4\la_j D^n.
\]
Choosing $C=2^{a_0}\geqslant C_4$ for a positive integer $a_0$ and then fixing $C'$ sufficiently large completes the proof.
\end{proof}

\begin{lem}\label{lem:LP}
Let $1<s<\infty$.
\begin{enumerate}
\item[\textup{(i)}] Let $\{Z_j\}$ be a finite sequence in $L^2\cap L^s(\R^n)$. Suppose that $\supp\widehat{Z_j}$ lies in one of the following three families, the same for all $j$,
\[
 \ang_j,\qquad
 \{\xi:c_1R(j)\leqslant R_j(\xi)\leqslant c_2R(j)\},\qquad
 \{\xi:c_1 2^{j(\beta+1)}\leqslant|\xi_1|\leqslant c_2 2^{j(\beta+1)}\}.
\]
Here $0<c_1<c_2$, $R(j)>0$, and the middle bands overlap at most $M$ times after twofold enlargement. Then, with $C_s$ depending also on $c_1,c_2,M$ but independent of the number of terms,
\begin{equation}\label{LP}
 \Big\|\sum_j Z_j\Big\|_s\leqslant C_s\Big\|\Big(\sum_j|Z_j|^2\Big)^{1/2}\Big\|_s.
\end{equation}
\item[\textup{(ii)}] Let $\{H_j\}$ be a finite sequence of nonnegative functions with $X=\|\sum_j H_j\|_s<\infty$. For $R(j)>0$, if $L_j$ is any of $P_{j,R(j)}$, $B_{j,R(j)}$, $I-P_{j,R(j)}$, $I$, or convolution with $W_{j,R(j)}$, then
\begin{equation}\label{positive}
 \Big\|\sum_j|L_j H_j|\Big\|_s\leqslant C_s X.
\end{equation}
If, in addition, $\{L_j H_j\}$ satisfies the hypotheses of \textup{(i)}, then
\begin{equation}\label{absorb}
 \Big\|\sum_j L_j H_j\Big\|_s\leqslant C_s X^{1/2}\Big(\sum_j\|L_j H_j\|_s^s\Big)^{1/(2s)}.
\end{equation}
\end{enumerate}
\end{lem}

\begin{proof}
(i) Select Fourier multipliers $Q_j$ with symbols $\theta_j$ satisfying $Q_j Z_j=Z_j$. In the cone case $\supp\widehat{Z_j}\subset\ang_j$, choose $\widetilde{\chi}\in C_c^\infty((0,\infty))$ equal to one on $[c_\ang/2,2/c_\ang]$ and set, for $\xi_1\cdots\xi_n\ne 0$,
\[
 \theta_j(\xi)=1-\prod_{i\ne l}\Big(1-\widetilde{\chi}\big(2^{-j(p_i-p_l)}|\xi_i/\xi_l|\big)\Big).
\]
For $i\ne l$, put $t_j=2^{-j(p_i-p_l)}|\xi_i/\xi_l|$. As $p_i\ne p_l$,
\[
 \#\{j:t_j\in\supp\widetilde\chi\}\leqslant C,\qquad
 \xi_i\partial_{\xi_i}\widetilde\chi(t_j)
 =-\xi_l\partial_{\xi_l}\widetilde\chi(t_j)=t_j\widetilde\chi'(t_j).
\]
Thus for $\nu\in\{0,1\}^n$ and $\epsilon_j=\pm1$,
\[
 \sup_{\xi_1\cdots\xi_n\ne 0}\Big|\xi^\nu\partial_\xi^\nu\sum_j\epsilon_j\theta_j(\xi)\Big|\leqslant C.
\]
For bands and strips the same estimate follows by the chain rule and bounded overlap of the enlarged cutoffs. Integration in each differentiated variable and the Marcinkiewicz multiplier theorem \cite[Theorem~6.2.4]{Graf} give
\[
 \int_{2^l\leqslant|t|<2^{l+1}}\frac{dt}{|t|}=2\log2,\qquad
 \sup_{\epsilon_j=\pm1}\Big\|\sum_j\epsilon_j Q_j^*\Big\|_{L^{s'}\to L^{s'}}\leqslant C_s.
\]
For $h\in\mathscr{S}(\R^n)$ and independent Rademacher signs, H\"older's and Khintchine's inequalities yield
\[
 \Big|\Big\langle\sum_j Z_j,h\Big\rangle\Big|
 =\Big|\mathbb{E}_\epsilon\Big\langle\sum_j\epsilon_j Z_j,\sum_j\epsilon_j Q_j^* h\Big\rangle\Big|
 \leqslant C_s\Big(\mathbb{E}_\epsilon\Big\|\sum_j\epsilon_j Z_j\Big\|_s^s\Big)^{1/s}\|h\|_{s'}
 \leqslant C_s\Big\|\Big(\sum_j|Z_j|^2\Big)^{1/2}\Big\|_s\|h\|_{s'},
\]
which proves \eqref{LP} by duality.

(ii) Since $|L_j H_j|\leqslant C(H_j+W_{j,R(j)}*H_j)$ and $W_{j,R(j)}$ is even, testing against $w\geqslant 0$ with $\|w\|_{s'}=1$ gives
\[
 \int_{\R^n}\sum_j|L_j H_j|w\,dx
 \leqslant C\int_{\R^n}\Big(\sum_j H_j\Big)(w+\mathcal{M}w)\,dx\leqslant C_s X,
\]
proving \eqref{positive}. Finally, when $Z_j=L_j H_j$ obeys (i), $\sum_j|Z_j|^2\leqslant (\sup_j|Z_j|)\sum_j|Z_j|$, so \eqref{LP}, H\"older's inequality and \eqref{positive} yield
\[
 \Big\|\sum_j Z_j\Big\|_s
 \leqslant C_s\|\sup_j|Z_j|\|_s^{1/2}\Big\|\sum_j|Z_j|\Big\|_s^{1/2}
 \leqslant C_s\Big(\sum_j\|Z_j\|_s^s\Big)^{1/(2s)}X^{1/2},
\]
which is \eqref{absorb}.
\end{proof}

\subsection{An estimate for each layer and interpolation}\label{fixedlayer}

\begin{prop}\label{prop:fixedlayer}
Fix an integer $\ell\geqslant 0$, and put $d=d_j=2^\ell\la_j^{-1/(n+1)}$ and $\Lambda=2^{(n+1)\ell}$. For any finite set of retained scales $j$ satisfying $d_j<c_0$ and any complex numbers $\epsilon_j$ with $|\epsilon_j|=1$,
\begin{equation}\label{layer}
 \Big\|\sum_j\epsilon_j G_{jd}\Big\|_q\leqslant C(1+\ell)\|f\|_q.
\end{equation}
Furthermore, writing $U_{j\ell}=\sum_v S_{jdv}$, for $2\leqslant p<2n$ with $\frac1p=\frac{1-\theta}{2}+\frac{\theta}{2n}$ we have
\begin{equation}\label{strong}
 \Big\|\sum_j\la_j^{(1/2+1/p)/(n+1)}U_{j\ell}\Big\|_{L^p\to L^p}
 \leqslant C_p(1+\ell)^\theta 2^{-(1-\theta)\ell/n}.
\end{equation}
\end{prop}

\begin{proof}
For $f\in\mathscr{S}(\R^n)$ choose $\phi\in C_c^\infty(\R\setminus\{0\})$ with $\phi(2^{-j(\beta+1)}\xi_1)=1$ on the caps. Put
\[
 \widehat{f_j}(\xi)=\phi(2^{-j(\beta+1)}\xi_1)\widehat f(\xi),
 \qquad S_{jdv}f_j=S_{jdv}f.
\]
By Plancherel's theorem, bounded overlap and the uniform $L^1$ kernel bounds,
\[
 \sum_j\|f_j\|_2^2+\sum_{j,v}\|\Pi_{jdv}f\|_2^2\leqslant C\|f\|_2^2,\qquad
 \sup_j\|f_j\|_\infty+\sup_{j,v}\|\Pi_{jdv}f\|_\infty\leqslant C\|f\|_\infty.
\]
Interpolating gives $\sum_j\|f_j\|_q^q\leqslant C\|f\|_q^q$, and \eqref{same} yields
\begin{equation}\label{gj}
 \sum_j\|G_{jd}\|_q^q\leqslant C\sum_{j,v}\|\Pi_{jdv}f\|_q^q\leqslant C\|f\|_q^q.
\end{equation}

Set $s=q/2=n$, $H_j=|G_{jd}|^2$ and $X=\|\sum_j H_j\|_s$. With $C=2^{a_0}$ from Lemma~\ref{sectors} and $m=\Lambda/d=2^{(n+1)\ell}/d$, decompose
\[
 H_j=(I-P_{j,Cm})H_j+\sum_{u=1}^{a_0+(n+1)\ell}B_{j,2^u/d}H_j+P_{j,1/d}H_j.
\]
By Lemma~\ref{sectors},
\[
 \supp((I-P_{j,Cm})H_j)^\wedge\subset\ang_j,\qquad
 \supp(B_{j,2^u/d}H_j)^\wedge\subset
 \{\xi:2^{u-1}\leqslant R_j(\xi)d_j\leqslant 2^{u+1}\}.
\]
Since $R_{j+1}d_{j+1}\leqslant R_jd_j/2$, for each $u$ the enlarged bands have bounded overlap. For $L_j=I-P_{j,Cm}$ or $B_{j,2^u/d}$, \eqref{absorb}, $\|L_j\|_{L^s\to L^s}\leqslant C$ and \eqref{gj} yield
\[
 \Big\|\sum_j L_j H_j\Big\|_s
 \leqslant CX^{1/2}\Big(\sum_j\|L_j H_j\|_s^s\Big)^{1/(2s)}
 \leqslant CX^{1/2}\Big(\sum_j\|G_{jd}\|_q^q\Big)^{1/q}
 \leqslant CX^{1/2}\|f\|_q.
\]
Summing the $1+a_0+(n+1)\ell$ such pieces contributes at most $C_1(1+\ell)X^{1/2}\|f\|_q$ in $L^s(\R^n)$.

To treat $\sum_j P_{j,1/d}H_j$, we first prove that for $1\leqslant R\leqslant 1/d$ and $L_{j,R}\in\{P_{j,R},B_{j,R}\}$,
\begin{equation}\label{coarse}
 \|L_{j,R}H_j\|_s\leqslant C\Lambda^{2/q-2/n}(Rd)^{1-2/q}\|f_j\|_q^2.
\end{equation}
By $R\leqslant1/d\leqslant m$, Lemma~\ref{sectors} and $2|ab|\leqslant |a|^2+|b|^2$ over the boundedly many neighbors of each $v$,
\[
 L_{j,R}(g_{jdv}\overline{g_{jdw}})=0\quad(|v-w|>C'd),\qquad
 |L_{j,R}H_j|\leqslant C\sum_v W_{j,R}*|g_{jdv}|^2.
\]
Put
\[
 \Delta=\la_j2^j d,\qquad k_v=\left\lfloor-\frac{\Sigma_1(v)}{2\pi d}+\frac12\right\rfloor .
\]
By \eqref{frenet}, $v\in d\Z$ and $C^{-1}\leqslant|\Sigma_1'|\leqslant C$, on the cap at $v$ we have
\[
 \sup_k\#\{v:k_v=k\}\leqslant C,\qquad
 |\xi_1/\Delta-k_v|\leqslant C.
\]
Choose $\widetilde\psi\in C_c^\infty(\R)$ equal to one on $[-C,C]$. Then
\[
 (Q_k h)^\wedge(\xi)=\widetilde\psi(\xi_1/\Delta-k)\widehat h(\xi),
 \qquad u_v=Q_{k_v}f_j,\qquad S_{jdv}u_v=S_{jdv}f.
\]
\[
 Q_k h(x)=\int_{\R}e^{2\pi ikt}\check{\widetilde\psi}(t)h(x-te_1/\Delta)\,dt,\qquad
 \sup_{0\leqslant t\leqslant1}\sum_{a\in\Z}|\check{\widetilde\psi}(t+a)|<\infty .
\]
Periodization on $[0,1]$, Parseval's identity and Cauchy--Schwarz yield
\[
 \sum_{k\in\Z}|Q_k h(x)|^2
 =\int_0^1\Big|\sum_{a\in\Z}\check{\widetilde{\psi}}(t+a)h(x-(t+a)e_1/\Delta)\Big|^2\,dt
 \leqslant C\int_{\R}|\check{\widetilde{\psi}}(t)|\,|h(x-te_1/\Delta)|^2\,dt.
\]
Minkowski's inequality in $L^{q/2}$ and the multiplicity bound give
\[
 \Big\|\Big(\sum_v|u_v|^2\Big)^{1/2}\Big\|_q\leqslant C\|f_j\|_q.
\]

For $w\geqslant0$, $\|w\|_{s'}=1$, put
\[
 W=W_{j,R}*w\in C(\R^n),\qquad \|W\|_{s'}\leqslant C,\qquad W(y+E_j u)\leqslant(1+R|u|)^N W(y).
\]
If the integrable kernel of $B$ is supported in a compact set $K$, then $W_K^*(y)=\sup_{z\in K}W(y+z)$ satisfies $W_K^*(x-z)\geqslant W(x)$ for $z\in K$. Hence
\[
 \int_{\R^n}|Bu|^2 W\,dx
 =\int_0^\infty\|\chi_{\{W>t\}}B(\chi_{\{W_K^*>t\}}u)\|_2^2\,dt
 \leqslant \|B\|_{L^2\to L^2}^2\int_{\R^n}|u(y)|^2 W_K^*(y)\,dy.
\]
Choose $A_0\geqslant4$ so that $\Gamma(\{|s-v|\leqslant Cd\})\subset B(\Gamma(v),A_0d/2)$ in Lemma~\ref{one}. Write $S_{jdv}=\sum_{h\geqslant0}B_h$ by restricting its kernel to
\[
 \begin{cases}
 |E_j^{-1}x-\Gamma(v)|\leqslant A_0d,&h=0,\\
 2^{h-1}A_0d<|E_j^{-1}x-\Gamma(v)|\leqslant 2^hA_0d,&h\geqslant1.
 \end{cases}
\]
By Lemma~\ref{one} and $md=\Lambda$,
\begin{align*}
 \|B_h\|_{L^2\to L^2}&\leqslant \|K_{B_h}\|_1\leqslant C_Md(2^h\Lambda)^{-M}\qquad(h\geqslant1),\\
 \|B_0\|_{L^2\to L^2}&\leqslant\|S_{jdv}\|_{L^2\to L^2}+\sum_{h\geqslant1}\|B_h\|_{L^2\to L^2}\leqslant Cd\Lambda^{-1/n}.
\end{align*}
Since $Rd\leqslant1$,
\[
 \sup_{|E_j^{-1}z-\Gamma(v)|\leqslant2^hA_0d}W(y+z)
 \leqslant (1+A_0 2^h)^N W_v(y),\qquad W_v(y)=W(y+E_j\Gamma(v)).
\]
Taking $M>N+2$, we obtain
\[
\begin{aligned}
 \|S_{jdv}u_v\|_{L^2(W)}
 &\leqslant \sum_{h\geqslant 0}\|B_h u_v\|_{L^2(W)}\\
 &\leqslant C\Big[d\Lambda^{-1/n}+\sum_{h\geqslant 1}d(2^h\Lambda)^{-M}(1+A_0 2^h)^{N/2}\Big]\|u_v\|_{L^2(W_v)}
  \leqslant Cd\Lambda^{-1/n}\|u_v\|_{L^2(W_v)}.
\end{aligned}
\]
Multiplying by $\la_j^{1/q}$, squaring and summing over $v\in I$ yields
\[
 \sum_v\int_{\R^n}|g_{jdv}|^2 W\,dx
 \leqslant C\la_j^{2/q}d^2\Lambda^{-2/n}\int_{\R^n}\Big(\sum_v|u_v(y)|^2\Big)\sup_{z\in I}W(y+E_j\Gamma(z))\,dy.
\]
For a $1/R$-net $\mathcal N\subset I$, $\#\mathcal N\leqslant CR$, the Lipschitz bound for $\Gamma$ gives
\begin{align*}
 \sup_{z\in I}W(y+E_j\Gamma(z))^{s'}&\leqslant C\sum_{z\in\mathcal{N}}W(y+E_j\Gamma(z))^{s'},\\
 \Big\|\sup_{z\in I}W(\cdot+E_j\Gamma(z))\Big\|_{s'}&\leqslant CR^{1/s'}\|W\|_{s'}\leqslant CR^{1/s'}.
\end{align*}
By H\"older's inequality and the square function bound for $u_v$,
\[
 \int_{\R^n}|L_{j,R}H_j|w\,dx\leqslant C\la_j^{2/q}d^2\Lambda^{-2/n}R^{1/s'}\|f_j\|_q^2.
\]
Since $1/s'=1-2/q$ and $\la_j^{2/q}d^2=\Lambda^{2/q}d^{1-2/q}$, taking the supremum over $w$ establishes \eqref{coarse}.

Returning to $\sum_j P_{j,1/d_j}H_j$, put $N_j=\lfloor\log_2(1/d_j)\rfloor$ and expand
\[
 P_{j,1/d_j}=P_{j,2^{-N_j}/d_j}+\sum_{h=0}^{N_j-1}B_{j,2^{-h}/d_j}.
\]
Put $\nu=1-2/q>0$. Since $1\leqslant2^{-N_j}/d_j<2$, $\Lambda^{2/q-2/n}\leqslant1$, $\|f_j\|_q\leqslant C\|f\|_q$ and $d_j$ decreases geometrically, \eqref{coarse} gives
\[
 \sum_j\|P_{j,2^{-N_j}/d_j}H_j\|_s
 \leqslant C\sum_j d_j^\nu\|f_j\|_q^2\leqslant C\|f\|_q^2.
\]
For fixed $h$ the enlarged bands of $B_{j,2^{-h}/d_j}$ have bounded overlap. Again by \eqref{coarse},
\[
 \Big(\sum_{N_j>h}\|B_{j,2^{-h}/d_j}H_j\|_s^s\Big)^{1/s}
 \leqslant C2^{-h\nu}\Big(\sum_j\|f_j\|_q^q\Big)^{1/s}
 \leqslant C2^{-h\nu}\|f\|_q^2.
\]
By \eqref{absorb},
\[
 \Big\|\sum_{N_j>h}B_{j,2^{-h}/d_j}H_j\Big\|_s
 \leqslant C2^{-h\nu/2}X^{1/2}\|f\|_q.
\]
Summing in $h$ and adding the preceding bounds, we have
\[
 X\leqslant C\|f\|_q^2+C(1+\ell)X^{1/2}\|f\|_q
 \quad\Longrightarrow\quad X^{1/2}\leqslant C(1+\ell)\|f\|_q.
\]
Applying \eqref{LP} on the strips $C^{-1}2^{j(\beta+1)}\leqslant|\xi_1|\leqslant C2^{j(\beta+1)}$ gives \eqref{layer},
\[
 \Big\|\sum_j\epsilon_j G_{jd}\Big\|_q\leqslant CX^{1/2}\leqslant C(1+\ell)\|f\|_q.
\]

Finally, for fixed $\ell$ the caps of width $d_j$ have bounded overlap in $v$ for each $j$, and the strips containing their supports have bounded overlap in $j$. Thus Plancherel's theorem and \eqref{onecap} give
\[
 \Big\|\sum_j\epsilon_j\la_j^{1/(n+1)}U_{j\ell}\Big\|_{L^2\to L^2}
 \leqslant C\sup_j\la_j^{1/(n+1)}d_j\Lambda^{-1/n}
 =C\Lambda^{1/(n+1)-1/n}=C2^{-\ell/n}.
\]
Apply Stein's interpolation theorem to
\[
 \sum_j \la_j^{(1-z)/(n+1)+z/q}U_{j\ell},\qquad 0\leqslant\operatorname{Re}z\leqslant1.
\]
The preceding $L^2$ bound and \eqref{layer} on the two boundary lines yield \eqref{strong}. Now
\[
 \frac{1-\theta}{n+1}+\frac{\theta}{q}=\frac{1/2+1/p}{n+1},\qquad
 \sum_{\ell\geqslant0}(1+\ell)^\theta 2^{-(1-\theta)\ell/n}<\infty\quad(0\leqslant\theta<1).
\]
Sum over $\ell$ and the charts, and add the estimates for $T_0$, $S_{j,-1}$, $A_j^{(0)}$ and the initial scales. By \eqref{tail} and $T^*=JTJ$, strong type $(p,p)$ follows on
\[
 (n+1)r=\frac12+\frac1p\quad(2\leqslant p<2n),\qquad
 (n+1)r=\frac32-\frac1p\quad(2n/(2n-1)<p\leqslant2).
\]
\end{proof}

\section{An estimate for \texorpdfstring{$2^b\leqslant \la_j d^n<2^{b+1}$}{a fixed range of frequencies}}\label{height}

Assume $\beta=2n\alpha$, $q=2n$ and $r=1/q$. On each chart we shall prove
\begin{equation}\label{restricted}
 \Big\|\sum_j F_j\Big\|_q\leqslant C|E|^{1/q}\qquad(|f|\leqslant \chi_E,\ |E|<\infty),
\end{equation}
uniformly over finite sets of retained scales. The power $1/q-1/p$ of $m=\la_jd^n$ in \eqref{estimate} changes sign at $p=q$. Accordingly, by \eqref{energy},
\[
 \cB_b=\big\{(j,d):2^b\leqslant \la_j d^n<2^{b+1}\big\},\qquad
 \cE_b=\sum_{(j,d)\in\cB_b}\sum_v\|\Pi_{jdv}f\|_2^2,\qquad
 \sum_{b\in\Z}\cE_b\leqslant C|E|.
\]
Since $d=2^\ell\la_j^{-1/(n+1)}$,
\begin{align*}
 \la_j(2d)^n=2^n m
 &\quad\Longrightarrow\quad \#\{d:(j,d)\in\cB_b\}\leqslant 1,\\
 2^b\leqslant 2^{n\ell+j\beta/(n+1)}<2^{b+1}
 &\quad\Longleftrightarrow\quad
 j\in\tfrac{n+1}{\beta}[b-n\ell,b+1-n\ell).
\end{align*}
Thus each $\ell$ gives at most $1+(n+1)/\beta$ indices $j$. As $\Lambda=2^{(n+1)\ell}$, for $c>0$ we have
\begin{equation}\label{count}
 \sum_{(j,d)\in\cB_b}\Lambda^{-c}\leqslant C\sum_{\ell\geqslant 0}2^{-c(n+1)\ell}\leqslant C_c.
\end{equation}

\begin{prop}\label{group}
Suppose $\beta=2n\alpha$, $q=2n$, $|f|\leqslant\chi_E$ and $|E|<\infty$. Let $\cI\subset(2(n-1),n(n+1))$ be a closed interval with $q\in\cI^\circ$. For $b\in\Z$ and integers $k\geqslant 0$, take any subcollection of retained pairs
\[
 \mathcal{A}\subset\{(j,d)\in\cB_b:2^k d<c_0\}.
\]
For $(j,d)\in\mathcal{A}$, let $\mathcal W_j$ partition $\R$ into half-open intervals of length $2^k d$. Then, for $p\in\cI$ and $\eps>0$,
\begin{equation}\label{gbound}
 \Big\|\sum_{(j,d)\in\mathcal{A}}\sum_{w\in\mathcal{W}_j}\Big|\sum_{v\in w}g_{jdv}\Big|^2\Big\|_{p/2}
 \leqslant C_{\eps,\cI}2^{\eps k+b(2/q-2/p)}\cE_b^{2/p}.
\end{equation}
\end{prop}

\begin{proof}
Both exponents on the right of \eqref{gbound} are affine in $1/p$. By H\"older's inequality it suffices to consider the endpoints of $\cI$. For $(j,d)\in\mathcal A$ put
\[
 H_j=\sum_{w\in\mathcal{W}_j}\Big|\sum_{v\in w}g_{jdv}\Big|^2,\qquad
 a_j=\sum_v e_{jdv},\qquad s=p/2,\qquad
 X=\Big\|\sum_j H_j\Big\|_s,
\]
where $j$ determines $d,m,\ell,\Lambda$. Since $g_{jdv}\in L^1\cap L^\infty$, we have $H_j\in L^2\cap L^s$, $X<\infty$ and $\sum_j a_j\leqslant\cE_b$.

Let $2(n-1)<\widetilde p<n(n+1)$ and $\rho>0$. Apply \eqref{dec} with exponent $\rho/2$ on $w\cap I_0$ if $d\leqslant |w\cap I_0|\leqslant 2^k d$. Shorter intersections contain at most one center. By \eqref{estimate} and H\"older's inequality over the at most $C/d$ centers in $I_0$,
\begin{equation}\label{direct}
\begin{aligned}
 \|H_j\|_{\widetilde{p}/2}
 &\leqslant \sum_{w\in\mathcal{W}_j}\Big\|\sum_{v\in w}g_{jdv}\Big\|_{\widetilde{p}}^2
  \leqslant C_\rho 2^{\rho k}\sum_v\|g_{jdv}\|_{\widetilde{p}}^2\\
 &\leqslant C_\rho 2^{\rho k}d^{1-2/\widetilde{p}}m^{2/q-2/\widetilde{p}}(d^{-1})^{1-2/\widetilde{p}}a_j^{2/\widetilde{p}}
  \leqslant C_\rho 2^{\rho k+b(2/q-2/\widetilde{p})}a_j^{2/\widetilde{p}}.
\end{aligned}
\end{equation}
Fix $2(n-1)<q_0<\inf\cI$. For every ball $Q\subset\R^n$ of radius $1/R$, $1\leqslant R\leqslant m$, we claim that
\begin{equation}\label{sweep}
 \Big(\frac{1}{|Q|}\int_Q|g_{jdv}(E_j y)|^{q_0}\,dy\Big)^{1/q_0}
 \leqslant C\la_j^{1/q}d\Lambda^{-1/q_0}(1+dR)^{1/q_0}.
\end{equation}
Write $K=K_{jdv}$ and $\widetilde f(y)=f(E_jy)$. The arc $A=\Gamma(\{|s-v|\leqslant Cd\})$ has length at most $Cd$. Hence for some $z_\nu\in A$,
\[
 A\subset\bigcup_{\nu=1}^{J}B(z_\nu,1/R),\qquad
 J\leqslant C(1+dR),\qquad
 U=3Q-A\subset\bigcup_{\nu=1}^J(4Q-z_\nu).
\]
Thus $|U|\leqslant C(1+dR)|Q|$. If $y\in Q$ and $y-z\notin U$, then $\operatorname{dist}(z,A)>1/R$. By \eqref{onecap} and Lemma~\ref{one} with $L=m/R$,
\begin{align*}
 |Q|^{-1/q_0}\|K*(\widetilde{f}\chi_U)\|_{L^{q_0}(Q)}
 &\leqslant Cd\Lambda^{-1/q_0}(|U|/|Q|)^{1/q_0}\leqslant Cd\Big(\frac{1+dR}{\Lambda}\Big)^{1/q_0},\\
 \|K*(\widetilde{f}\chi_{U^c})\|_{L^\infty(Q)}
 &\leqslant \int_{\operatorname{dist}(z,A)>1/R}|K(z)|\,dz
  \leqslant C_M d(R/m)^M\leqslant C_M d\Big(\frac{1+dR}{\Lambda}\Big)^{1/q_0}
\end{align*}
since $R/m=dR/\Lambda\leqslant 1$. This proves \eqref{sweep} as $g_{jdv}(E_jy)=\la_j^{1/q}(K*\widetilde f)(y)$.

For $x=E_j y$, $W_{j,R}(x)\,dx=R^n(1+R|y|)^{-N}\,dy$. Covering each ball of radius $2^a/R$ by at most $C2^{an}$ balls of radius $1/R$, H\"older's inequality and \eqref{sweep} give
\[
 \|W_{j,R}*|g_{jdv}|^2\|_\infty
 \leqslant C\sum_{a\geqslant 0}2^{a(n-N)}\sup_Q\Big(\frac{1}{|Q|}\int_Q|g_{jdv}(E_j y)|^{q_0}\,dy\Big)^{2/q_0}
 \leqslant C\la_j^{2/q}d^2\Big(\frac{1+dR}{\Lambda}\Big)^{2/q_0}.
\]
For $L_{j,R}=P_{j,R}$ or $B_{j,R}$, Cauchy--Schwarz and $\#(w\cap d\Z)=2^k$ give
\[
 H_j\leqslant 2^k\sum_v |g_{jdv}|^2,\qquad
 |L_{j,R}H_j|\leqslant C2^k\sum_v W_{j,R}*|g_{jdv}|^2.
\]
Since $\#\{v\}\leqslant C/d$ and $\la_j^{2/q}d=m^{2/q}\leqslant 2^{(2b+2)/q}$, we obtain
\begin{equation}\label{supgroup}
 \|L_{j,R}H_j\|_\infty\leqslant C2^{k+2b/q}\Big(\frac{1+dR}{\Lambda}\Big)^{2/q_0}
 \qquad(1\leqslant R\leqslant m).
\end{equation}
Putting $t=q_0/p\in(0,1)$ and $u=\min\{\rho/4,1/2\}$, H\"older's inequality gives
\[
 \|L_{j,R}H_j\|_{p/2}\leqslant \|L_{j,R}H_j\|_{p/2}^{1-u}\|L_{j,R}H_j\|_{q_0/2}^{ut}\|L_{j,R}H_j\|_\infty^{u(1-t)}.
\]
Use the uniform $L^1$ kernel bound and \eqref{direct} with $\rho/4$ in the first two factors, and \eqref{supgroup} in the last. Since
\begin{align*}
 (1-u)\frac2p+ut\frac2{q_0}&=\frac2p,\\
 (1-u)\Big(\frac2q-\frac2p\Big)+ut\Big(\frac2q-\frac2{q_0}\Big)+u(1-t)\frac2q
 &=\frac2q-\frac2p,\\
 (1-u+ut)\frac{\rho}{4}+u(1-t)&\leqslant \frac{\rho}{4}+u\leqslant\rho,
\end{align*}
we obtain, with $\gamma=2u(1-t)/q_0>0$,
\begin{equation}\label{gain}
 \|L_{j,R}H_j\|_{p/2}
 \leqslant C_\rho 2^{\rho k+b(2/q-2/p)}a_j^{2/p}\Big(\frac{1+dR}{\Lambda}\Big)^\gamma
 \qquad(1\leqslant R\leqslant m).
\end{equation}

To sum over $j$, let $C=2^{a_0}$ be as in Lemma~\ref{sectors} and expand
\[
 H_j=P_{j,1/d}H_j+\sum_{h=0}^{(n+1)\ell-1}B_{j,2^{-h}m}H_j+\sum_{l=1}^{a_0}B_{j,2^l m}H_j+(I-P_{j,Cm})H_j
\]
(the first sum being empty when $\ell=0$), and put $Y=2^{\rho k+b(2/q-2/p)}\cE_b^{2/p}$. Taking $R=1/d$ in \eqref{gain} and applying H\"older's inequality and \eqref{count} gives
\[
 \sum_j\|P_{j,1/d}H_j\|_s
 \leqslant C_\rho 2^{\rho k+b(2/q-2/p)}\Big(\sum_{(j,d)\in\cB_b}\Lambda^{-\gamma p/(p-2)}\Big)^{1-2/p}
  \Big(\sum_j a_j\Big)^{2/p}
 \leqslant C_\rho Y.
\]
The bands have bounded overlap even after enlargement. Indeed, for fixed $l\in\Z$,
\[
 R_{j+1}(\xi)\leqslant\tfrac12R_j(\xi),\quad 2^b\leqslant m<2^{b+1}
 \quad\Longrightarrow\quad
 \#\{j:2^{l-2}m\leqslant R_j(\xi)\leqslant 2^{l+2}m\}\leqslant 6.
\]
For $h\geqslant0$ and $j\in J_h=\{j:(n+1)\ell>h\}$,
\[
 1/d<R=2^{-h}m\leqslant m,\qquad
 \frac{1+dR}{\Lambda}=\Lambda^{-1}+2^{-h}\leqslant 2^{1-h}.
\]
Since $(a_j^{2/p})^s=a_j$, \eqref{gain} and \eqref{absorb} give
\[
 \Big(\sum_{j\in J_h}\|B_{j,2^{-h}m}H_j\|_s^s\Big)^{1/s}\leqslant C_\rho 2^{-h\gamma}Y,\qquad
 \Big\|\sum_{j\in J_h}B_{j,2^{-h}m}H_j\Big\|_s\leqslant C_\rho 2^{-h\gamma/2}X^{1/2}Y^{1/2}.
\]
All products in $H_j$ have equal widths, so $\supp((I-P_{j,Cm})H_j)^\wedge\subset\ang_j$ by Lemma~\ref{sectors}. By \eqref{direct} and \eqref{absorb},
\[
 \Big\|\sum_j L_jH_j\Big\|_s\leqslant C_\rho X^{1/2}Y^{1/2}
 \quad\big(L_j=I-P_{j,Cm}\ \text{or}\ L_j=B_{j,2^lm},\ 1\leqslant l\leqslant a_0\big).
\]
Thus by Young's inequality,
\[
 X\leqslant C_\rho\Big[Y+\Big(1+a_0+\sum_{h\geqslant 0}2^{-h\gamma/2}\Big)X^{1/2}Y^{1/2}\Big]
 \leqslant \frac12 X+C_\rho' Y.
\]
Choosing $0<\rho<\eps$ completes the proof of \eqref{gbound}.
\end{proof}

\section{The case \texorpdfstring{$\beta=2n\alpha$}{beta=2n alpha}}\label{trans}

Let $r=1/q$, $q=2n$, $|f|\leqslant\chi_E$ and $|E|<\infty$. We have
\[
 |F_j|^2=\sum_d |G_{jd}|^2+2\operatorname{Re}\sum_{D>d}G_{jD}\overline{G_{jd}}.
\]
For $D=2^kd$, $k\geqslant0$, fix $C$ as in Lemma~\ref{sectors} and put
\[
 V_{j,D,d}=P_{j,C\la_j D^n}\big(G_{jD}\overline{G_{jd}}\big),\qquad
 \mathcal{V}_{b,k}=\sum_{\substack{(j,d)\in\cB_b\\ D=2^k d<c_0}}|V_{j,D,d}|.
\]

\begin{lem}\label{lem:low-diff}
Whenever $|f|\leqslant \chi_E$ and $|E|<\infty$,
\begin{equation}\label{remainder}
 \Big\|\sum_{b\in\Z,\,k\geqslant 0}\mathcal{V}_{b,k}\Big\|_n\leqslant C|E|^{1/n}.
\end{equation}
\end{lem}

\begin{proof}
Fix $b\in\Z$, $k\geqslant0$. For $(j,d)\in\cB_b$ and $D=2^kd<c_0$,
\[
 2^{b+nk}\leqslant\la_j D^n=2^{nk}\la_jd^n<2^{b+nk+1}
 \quad\Longrightarrow\quad (j,D)\in\cB_{b+nk}.
\]
Put $w_a=[aD,(a+1)D)$, $a\in\Z$, and
\[
 H_j(s)=\sum_{a\in\Z}\Big|\sum_{v\in w_a}g_{jsv}\Big|^2\quad(s\in\{d,D\}),\qquad
 U_a=\sum_{v\in w_a}g_{jDv},\qquad U_a'=\sum_{v\in w_a}g_{jdv}.
\]
By Lemma~\ref{sectors}, with $L_0=\lceil C'\rceil+1$,
\[
 |a-a'|>L_0\ \Longrightarrow\
 \operatorname{dist}(w_a,w_{a'})>C'D\ \Longrightarrow\
 P_{j,C\la_jD^n}(U_a\overline{U_{a'}'})=0.
\]
Thus
\[
 V_{j,D,d}=P_{j,C\la_j D^n}\Big(\sum_{|a-a'|\leqslant L_0}U_a\overline{U_{a'}'}\Big),
\]
and
\[
 \sum_{|a-a'|\leqslant L_0}|U_a|\,|U_{a'}'|
 \leqslant (2L_0+1)\sqrt{H_j(D)H_j(d)}.
\]
Each $j$ contributes at most one pair $(D,d)$. Cauchy--Schwarz first against $W_j=W_{j,C\la_jD^n}$ and then in $j$ gives
\[
 |V_{j,D,d}|\leqslant C\big(W_j*H_j(D)\big)^{1/2}\big(W_j*H_j(d)\big)^{1/2},\qquad
 \mathcal{V}_{b,k}\leqslant C\Big(\sum_j W_j*H_j(D)\Big)^{1/2}\Big(\sum_j W_j*H_j(d)\Big)^{1/2}.
\]

With $\cI$ as in Proposition~\ref{group}, choose $\sigma>0$ small and $p_-<q<p_+$ so that
\[
 \Big|\frac1a-\frac1q\Big|\leqslant\frac{3\sigma}{2}
 \ \Longrightarrow\ a\in\cI,\qquad
 \Big|\frac1{p_\pm}-\frac1q\Big|<\frac{\sigma}{2}.
\]
For $p=p_\pm$ put
\[
 \frac1{a_1}=\frac1p+\sigma,\qquad
 \frac1{a_2}=\frac1p-\sigma,\qquad
 0<\eps<\frac{n\sigma}{4}.
\]
Then $a_1,a_2\in\cI$ and
\[
 \frac1{a_1}+\frac1{a_2}=\frac2p,\qquad
 n\Big(\frac1q-\frac1{a_1}\Big)+\eps
 =n\Big(\frac1q-\frac1p-\sigma\Big)+\eps<-\frac{n\sigma}{4}.
\]
Apply H\"older's inequality and \eqref{positive} with $s=a_1/2,a_2/2$. Using \eqref{gbound} with loss $2\eps$ for $(b+nk,0)$ and $(b,k)$, respectively, we get
\begin{align*}
 \|\mathcal{V}_{b,k}\|_{p/2}
 &\leqslant C\Big\|\sum_j H_j(D)\Big\|_{a_1/2}^{1/2}\Big\|\sum_j H_j(d)\Big\|_{a_2/2}^{1/2}\\
 &\leqslant C_\eps 2^{(b+nk)(1/q-1/a_1)}\cE_{b+nk}^{1/a_1}\,2^{\eps k+b(1/q-1/a_2)}\cE_b^{1/a_2}\\
 &\leqslant C2^{-n\sigma k/4}2^{b(2/q-2/p)}(\cE_b+\cE_{b+nk})^{2/p}.
\end{align*}
Raising to the power $p/2$ and setting $c=n\sigma p_-/8>0$ gives
\begin{equation}\label{both}
 \|\mathcal{V}_{b,k}\|_{p/2}^{p/2}\leqslant C2^{-ck}2^{b(p/q-1)}(\cE_b+\cE_{b+nk})
 \qquad\big(p\in\{p_-,p_+\}\big).
\end{equation}

Put
\[
 \mathcal V_k=\sum_{b\in\Z}\mathcal V_{b,k},\quad
 t_i=2^{i/n}=2^{2i/q},\quad
 0<\delta<2\min_\pm\Big|\frac1{p_\pm}-\frac1q\Big|,\quad
 c_\delta^{-1}=\sum_{m\in\Z}2^{-\delta|m|}.
\]
Then
\[
 \{\mathcal V_k>t_i\}\subset
 \bigcup_{b\in\Z}\{\mathcal V_{b,k}>c_\delta t_i 2^{-\delta|b-i|}\}.
\]
For each $b,i\in\Z$ take
\[
 p=\begin{cases}p_-,&b>i,\\p_+,&b\leqslant i,\end{cases}
 \qquad c'=\min_\pm p_\pm\Big(\Big|\frac1{p_\pm}-\frac1q\Big|-\frac\delta2\Big)>0.
\]
Since
\[
 t_i^{n-p/2}2^{b(p/q-1)+\delta p|b-i|/2}
 =2^{-p(|1/p-1/q|-\delta/2)|b-i|}
 \leqslant 2^{-c'|b-i|}.
\]
Chebyshev's inequality and \eqref{both} yield
\[
 t_i^n|\{\mathcal{V}_k>t_i\}|
 \leqslant C\sum_{b\in\Z}t_i^{n-p/2}2^{\delta p|b-i|/2}\|\mathcal{V}_{b,k}\|_{p/2}^{p/2}
 \leqslant C2^{-ck}\sum_{b\in\Z}2^{-c'|b-i|}(\cE_b+\cE_{b+nk}).
\]
Since $t_{i+1}^n-t_i^n=t_i^n$, integrating the distribution function and invoking \eqref{energy} yields
\[
 \|\mathcal{V}_k\|_n^n
 =\sum_{i\in\Z}\int_{t_i}^{t_{i+1}}nt^{n-1}|\{\mathcal{V}_k>t\}|\,dt
 \leqslant \sum_{i\in\Z}t_i^n|\{\mathcal{V}_k>t_i\}|
 \leqslant C2^{-ck}\sum_{b\in\Z}\cE_b\leqslant C2^{-ck}|E|.
\]
Taking $n$th roots and summing over $k\geqslant 0$ proves \eqref{remainder}.
\end{proof}

\subsection{Estimates at the two endpoints}

To deduce \eqref{restricted}, write for each $j$
\[
 V_j=\sum_d V_{j,d,d}+\sum_{D>d}(V_{j,D,d}+\overline{V_{j,D,d}}),\qquad
 Z_j=|F_j|^2-V_j.
\]
Since $\psi_0$ is real and even, $P_{j,R}$ commutes with conjugation. Each pair $D\geqslant d$ determines $(b,k)$ at scale $j$. By Lemmas~\ref{lem:low-diff} and \ref{sectors},
\[
 \Big\|\sum_j|V_j|\Big\|_n\leqslant 2\Big\|\sum_{b,k}\mathcal V_{b,k}\Big\|_n
 \leqslant C|E|^{1/n},\qquad
 \supp\widehat{Z_j}\subset\ang_j.
\]
Indeed, $I-P_{j,C\la_jD^n}$ removes $R_j(\xi)\leqslant C\la_jD^n$ and $\ang_j=-\ang_j$. Put $X=\|\sum_j |F_j|^2\|_n$. Since
\[
 \Big(\sum_j|Z_j|^2\Big)^{1/2}
 \leqslant \sum_j |V_j|+\sup_j|F_j|\,\Big(\sum_j|F_j|^2\Big)^{1/2},
\]
\eqref{LP}, H\"older's inequality, Proposition~\ref{single} and \eqref{energy} give
\begin{align*}
 X&\leqslant \Big\|\sum_j|V_j|\Big\|_n+C\Big\|\Big(\sum_j|Z_j|^2\Big)^{1/2}\Big\|_n
  \leqslant C|E|^{1/n}+C\|\sup_j|F_j|\|_q X^{1/2}\\
 &\leqslant C|E|^{1/n}+C\Big(\sum_j\|F_j\|_q^q\Big)^{1/q}X^{1/2}
  \leqslant C|E|^{1/n}+C|E|^{1/q}X^{1/2}.
\end{align*}
Young's inequality gives $X\leqslant \frac12 X+C|E|^{1/n}$. Applying \eqref{LP} on the strips $C^{-1}2^{j(\beta+1)}\leqslant|\xi_1|\leqslant C2^{j(\beta+1)}$ yields \eqref{restricted},
\[
 \Big\|\sum_j F_j\Big\|_q\leqslant CX^{1/2}\leqslant C|E|^{1/q}.
\]
Summing over the charts and adding $T_0$, $S_{j,-1}$, $A_j^{(0)}$ and the initial scales, we get
\[
 \sup_N\|T^{(N)}f\|_q\leqslant C(|E|^{1/q}+\|f\|_q)\leqslant C|E|^{1/q}
 \qquad(|f|\leqslant \chi_E,\ |E|<\infty).
\]

For a compactly supported simple function $f$, write
\[
 f=\sum_{l\in\Z}f_l,\qquad f_l=f\chi_{\{2^l<|f|\leqslant 2^{l+1}\}},\qquad
 |f_l|\leqslant 2^{l+1}\chi_{\{|f|>2^l\}}.
\]
By the monotonicity of $\mu_f$,
\[
 \sup_N\|T^{(N)}f\|_q
 \leqslant \sum_{l\in\Z}\sup_N\|T^{(N)}f_l\|_q
 \leqslant C\sum_{l\in\Z}2^{l+1}\mu_f(2^l)^{1/q}
 \leqslant 4C\sum_{l\in\Z}\int_{2^{l-1}}^{2^l}\mu_f(t)^{1/q}\,dt
 =4C\|f\|_{q,1}.
\]
For $f\in L^{q,1}$, truncate to $\{|x|\leqslant m,\ |f|\leqslant m\}$ and round both components toward zero to multiples of $1/m$. The resulting simple functions satisfy
\[
 |f_m|\leqslant |f|,\qquad f_m\to f\quad\text{a.e.},\qquad
 \{|f-f_m|>t\}\subset\{|f|>t/2\}.
\]
Dominated convergence in $x$ and then in $t$ gives
\[
 \mu_{f-f_m}(t)\to0\quad(t>0),\quad
 \mu_{f-f_m}(t)^{1/q}\leqslant\mu_f(t/2)^{1/q}\in L^1(dt)
 \quad\Longrightarrow\quad \|f-f_m\|_{q,1}\to0.
\]
Take $0\leqslant\varphi\in C_c^\infty(B(0,1))$, $\int\varphi=1$, $\varphi_\delta(x)=\delta^{-n}\varphi(x/\delta)$. For fixed $m$,
\[
 |\varphi_\delta*f_m|\leqslant m\chi_{B(0,m+1)}\quad(0<\delta<1),\qquad
 \varphi_\delta*f_m\to f_m\quad\text{a.e.}
\]
The same argument gives convergence in $L^{q,1}$. Hence $\mathscr S(\R^n)$ is dense in $L^{q,1}$.

By Minkowski's inequality and finiteness of the measure defining $T^{(N)}$,
\[
 \|g\|_q\leqslant\int_0^\infty\mu_g(t)^{1/q}\,dt=\|g\|_{q,1},\qquad
 \|T^{(N)}(f-f_m)\|_q\leqslant C_N\|f-f_m\|_{q,1}\to0.
\]
Letting $m\to\infty$ for fixed $N$ gives $\sup_N\|T^{(N)}f\|_q\leqslant C\|f\|_{q,1}$ since $\|f_m\|_{q,1}\leqslant\|f\|_{q,1}$. By \eqref{tail} on $\mathscr S(\R^n)$,
\[
 \limsup_{N,M\to\infty}\|T^{(N)}f-T^{(M)}f\|_q
 \leqslant C\inf_{\varphi\in\mathscr{S}(\R^n)}\|f-\varphi\|_{q,1}=0.
\]
Thus $Tf=\lim_N T^{(N)}f$ in $L^q$ and $\|Tf\|_q\leqslant C\|f\|_{q,1}$.

The cutoff $1-\rho(2^{N+1}t)$ is real. For $f\in\mathscr S(\R^n)$ and $0<|F|<\infty$ we have
\[
 (T^{(N)})^*=JT^{(N)}J,\qquad
 g=\chi_F\sgn(T^{(N)}f),\qquad |Jg|\leqslant\chi_{-F}.
\]
Hence the restricted strong-type estimate gives
\[
 \int_F|T^{(N)}f|\,dx=\big|\langle f,JT^{(N)}Jg\rangle\big|
 \leqslant \|f\|_{q'}\|T^{(N)}(Jg)\|_q\leqslant C\|f\|_{q'}|F|^{1/q}.
\]
Because $T^{(N)}f\to Tf$ in $L^{q'}(\R^n)$ by \eqref{tail} and hence in $L^1(F)$, letting $N\to\infty$ gives
\[
 \sup_{0<|F|<\infty}|F|^{-1/q}\int_F|Tf|\,dx\leqslant C\|f\|_{q'}.
\]
Write $\|h\|_{(q',\infty)}$ for the supremum on the left with $Tf$ replaced by $h$. For $F_R=\{|h|>t\}\cap B(0,R)$ with $|F_R|>0$,
\begin{align*}
 t|F_R|^{1/q'}&\leqslant |F_R|^{-1/q}\int_{F_R}|h|\,dx\leqslant\|h\|_{(q',\infty)},\\
 \int_F|h|\,dx&\leqslant\int_0^\infty\min\{|F|,u^{-q'}\|h\|_{q',\infty}^{q'}\}\,du
 =q|F|^{1/q}\|h\|_{q',\infty}.
\end{align*}
Letting $R\to\infty$, we get
\[
 \|h\|_{q',\infty}\leqslant\|h\|_{(q',\infty)}\leqslant q\|h\|_{q',\infty}.
\]
A Cauchy sequence $(h_m)$ in the middle norm converges to some $h$ in $L^1_{\rm loc}$, and
\[
 \|h_m-h\|_{(q',\infty)}\leqslant
 \liminf_{l\to\infty}\|h_m-h_l\|_{(q',\infty)}\longrightarrow0.
\]
Thus the space is complete. By density, $T$ and $T^{(N)}$ extend uniquely from $\mathscr S(\R^n)$ to $L^{q'}$ with uniform bounds. For $f\in L^{q'}$,
\[
 \limsup_{N\to\infty}\|T^{(N)}f-Tf\|_{(q',\infty)}
 \leqslant C\inf_{\varphi\in\mathscr S(\R^n)}\|f-\varphi\|_{q'}=0.
\]

\begin{proof}[Proof of Theorem~\ref{result}]
Section~2.1 proves (i). For (ii), Section~\ref{sec:interior} gives the interior estimates. The two boundary estimates follow from Section~\ref{sec:interior} and Proposition~\ref{prop:fixedlayer}, respectively, by $T^*=JTJ$,
\[
 \left.
 \begin{array}{ll}
 r=1/P,&P>2n,\\
 (n+1)r=1/2+1/P,&2\leqslant P<2n
 \end{array}
 \right\}\quad\Longrightarrow\quad \|Tf\|_p\leqslant C\|f\|_p,\qquad P=\max\{p,p'\}.
\]
At $\beta=2n\alpha$, we have proved
\[
 T:L^{q,1}\to L^q,\qquad T:L^{q'}\to L^{q',\infty},\qquad
 q=2n,\quad q'=\frac{2n}{2n-1}.
\]
Together with Proposition~\ref{prop:endpoint-fail}(i)--(ii), this proves (iii).
\end{proof}

\section*{Declaration of AI use}
During the preparation of this manuscript, the authors used ChatGPT to help perform mathematical computations, check proofs, and draft and edit the text. The authors take full responsibility for the mathematical arguments and the final content of the manuscript.

\section*{Acknowledgments}
J.~Chen, D.~Fan, S.~Ru and M.~Wang were partially supported by the National Natural Science Foundation of China under Grant No.~12571109 (J.~Chen, D.~Fan and S.~Ru), Grant No.~12371105 (D.~Fan), and Grant No.~12371100 (M.~Wang). Additional support was provided by the National Key R\&D Program of China under Grant No.~2022YFA1005703.

\end{document}